\documentclass[preprint,12pt,3p]{elsarticle}

\usepackage[centertags]{amsmath}
\usepackage{latexsym}
\usepackage{amsfonts}
\usepackage{amssymb}
\usepackage{amsthm}
\usepackage{caption} 
\usepackage{booktabs} 
\usepackage{rotating}
\usepackage{float} 
\usepackage{url}
\usepackage{hyperref}
\usepackage{doi}
\providecommand{\doi}[1]{doi\nolinkurl{#1}}

\usepackage{algorithm}

\usepackage{algpseudocode}
\usepackage{fancyhdr}
\usepackage [dvips]{epsfig}
\usepackage{newlfont}
\usepackage[latin1]{inputenc}
\usepackage[french,english]{babel}
\usepackage{tikz}
\usetikzlibrary{arrows.meta, positioning, calc, shapes, backgrounds, fit}

\usepackage{graphicx}
\usepackage{subcaption}
\usepackage{t1enc}
\usepackage{pifont}%
\usepackage {color}
\usepackage{pdfpages}
\usepackage{multicol}
\usepackage{fourier}
\usepackage{url}
\newcounter{local}
\renewcommand{\labelenumi}%
{\setcounter{local}{171+\value{enumi}}\ding{\value{local}}}

\graphicspath{{images/}}

\newcommand{\N}{\mathbb{N}}

\newcommand{\hypergeom}[5]{\mbox{$
_#1 F_#2\left. \!\! \left( \!\!\!\!
\begin{array}{c}
\multicolumn{1}{c}{\begin{array}{c} #3
\end{array}}\\[1mm]
\multicolumn{1}{c}{\begin{array}{c} #4
            \end{array}}\end{array}
\!\!\!\! \right| \displaystyle{#5}\right) $} }

\newtheorem{theorem}{Theorem}
\newtheorem{remark}[theorem]{Remark}
\theoremstyle{plain}
\newtheorem{proposition}[theorem]{Proposition}
\newtheorem{definition}[theorem]{Definition}
\newtheorem{corollary}[theorem]{Corollary}

\makeatletter 
\def \be {\begin{equation}}
\def \ee {\end{equation}}
\def \bea {\begin{eqnarray}}
\def \eea {\end{eqnarray}}
\def \bean {\begin{eqnarray*}}
\def \eean {\end{eqnarray*}}
\def \bd {\begin{definition}}
\def \ed {\end{definition}}
\def \bp {\begin{proposition}}
\def \ep {\end{proposition}}
\def  \br {\begin{remark}}
\def \er {\end{remark}}
\def \bt {\begin{theorem}}
\def \et {\end{theorem}}
\def \bc {\begin{corollary}}
\def \ec {\end{corollary}}

\journal{Neural Networks}

\begin{document}

\begin{frontmatter}


\title{Adaptive Hyperparameter Optimization of
Rational Chebyshev Physics-Informed Kolmogorov Arnold Networks
}

\author[Cam,Cam2]{P. Njionou Sadjang\corref{cor2}\fnref{k1}}

\author[Cam2]{E. S. Njitchoua \corref{cor1}}


\fntext[k1]{Corresponding author: pnjionou@yahoo.fr}

\address[Cam]{Department of Common Core, National Higher Polytechnic School,
University of Douala, Cameroon}
\address[Cam2]{Laboratory of Computer Sciences, Data Sciences and Artificial Intelligence, National Higher Polytechnic School, University of Douala, Cameroon}

\begin{abstract}
We present the mathematical formalization and a detailed algorithmic description of the \linebreak \texttt{EdgeAdaptiveRationalChebyKANLayer} architecture. Its core is an adaptive nonlinear normalization layer built around the hyperbolic map $\tanh((x-\mu)/\theta)$. By optimizing the center $\mu$ and the scale $\theta$ jointly with gradient descent, the network turns a rigid spectral basis into a localized adaptive approximator. This formulation mirrors established practice in the numerical solution of differential equations, where hyperparameters of orthogonal functions are tuned to the problem at hand. By uniting the Kolmogorov-Arnold representation theorem (KAN) with Pad\'{e} rational approximants and spectral projection onto the orthogonal Chebyshev polynomials of the first kind, the architecture addresses the gradient instabilities that arise when stiff partial differential equations (PDEs) are solved.
\end{abstract}

\end{frontmatter}

\section{Introduction}\label{sec:intro}

Physics-informed neural networks (PINNs)~\citep{raissi} have become a
standard way of applying machine learning to differential equations. The idea
is simple: a neural network represents the unknown solution, automatic
differentiation supplies its derivatives, and the governing equation, together
with the initial and boundary conditions, is enforced through the loss
function. No mesh is needed, measured data can be added to the loss without
changing the method, and forward and inverse problems are handled in the same
framework. These features explain why PINNs have spread so quickly through
computational mechanics, fluid dynamics, plasma physics and many other
fields~\citep{baty2024,ganga24,deresse23}.

In practice, however, PINNs are often hard to train, and they tend to fail in
fairly predictable situations. Solutions with boundary layers, steep fronts,
interfaces or weak singularities are difficult to represent with a multilayer
perceptron (MLP) of moderate size: such networks fit smooth, low-frequency
components first and resolve sharp features slowly, if at all, a behaviour
often referred to as spectral bias. The terms of
the loss can also compete with one another, the gradients of the residual
often dominating those of the boundary and initial terms~\citep{wang2021gradient}.
Fast advection, the Allen--Cahn equation with small diffusion and
convection-dominated transport are typical examples where a standard PINN
stagnates, and the difficulties grow further over long time horizons. Much of the literature therefore acts on the training rather than on
the network itself: adaptive weighting of the loss~\citep{wang2021gradient},
residual-based attention~\citep{rba2024}, residual-based
resampling of the collocation points~\citep{wu2023rad,adaptivepinn2024}, or time
structures borrowed from classical integrators~\citep{raissi}. These
techniques are effective, but they bring additional hyperparameters and
computational cost, and they make it harder to say how much of the final
accuracy is due to the approximating function itself.

Another line of work changes the network. Kolmogorov--Arnold networks
(KANs)~\citep{liu}, inspired by the Kolmogorov--Arnold representation
theorem~\citep{kolmogorov1957,arnold1957,hieber2021}, place learnable univariate functions
on the edges of the network instead of fixed activations on its nodes. A layer
then becomes a matrix of one-dimensional functions that can be plotted,
inspected and, in favourable cases, interpreted. Once these edge functions are
expanded in a basis, the choice of basis becomes the main design question. The
original KANs used B-splines, and radial basis functions~\citep{fastkan2024},
wavelets~\citep{wavkan2024} and Fourier series~\citep{fkan2024} have since been
tried; Chebyshev polynomials were soon proposed as a
cheaper and better-conditioned alternative~\citep{chebkan2024}, and
Chebyshev-based physics-informed KANs have given good results on a number of
benchmark PDEs~\citep{chebpikan2024,mostajeran2025}; other bases, such as wavelets, have
also been used in physics-informed KANs~\citep{patra24}. The reasons for this are well known
from approximation theory~\citep{mason,trefethen}: Chebyshev expansions are
near-minimax, interpolation at Chebyshev points is stable, and for analytic
functions the coefficients decay geometrically.

Two limitations remain, and they are the starting point of this paper. First,
a Chebyshev expansion is still a polynomial, and polynomials are poorly suited
to functions with nearby poles, singular derivatives or very thin layers: the
required degree grows quickly, and so does the risk of spurious oscillations.
Rational functions behave much better in exactly these situations, which is
the classical motivation for Pad\'e and Chebyshev--Pad\'e
approximation~\citep{baker,baker96,gragg,trefethen85,ndeuzoumbet}. Second, Chebyshev
polynomials are defined on $[-1,1]$, so the input of every edge has to be
mapped onto this interval. The map is usually an affine rescaling fixed before
training. It distributes resolution uniformly over the domain, whether or not
the solution needs it, and it offers no protection when hidden activations
drift outside the interval. Mostajeran and Faroughi~\citep{mostajeran2025}
showed that domain scaling has a strong influence on the performance of
Chebyshev-based PIKANs, which suggests letting the network choose the scaling
itself.

In this work we bring these two ideas together in a single layer, which we call
the Edge-Adaptive Rational Chebyshev KAN (EAR-ChebyKAN). Each edge function is
the ratio of two Chebyshev expansions with independent learnable coefficients
for the numerator and the denominator. Before evaluation, the input of each
edge is passed through the map $\xi=\tanh\big((x-\mu)/\theta\big)$, whose
centre $\mu$ and width $\theta>0$ are trained by gradient descent together with
the other parameters. This map keeps $\xi$ in $(-1,1)$ by construction and
allows the layer to concentrate its resolution where the solution varies most:
$\mu$ shifts the region of highest sensitivity, and a small $\theta$ magnifies
it. The hyperparameters of the orthogonal basis, which are normally fixed by
hand, thus become part of the optimisation. The main contributions of the
paper are the following.
\begin{itemize}
  \item We give a mathematical description of the EAR-ChebyKAN layer,
        including the adaptive hyperbolic map, the analytical sensitivities
        with respect to $\mu$ and $\theta$, and the rational Chebyshev--Pad\'e
        form of the edge functions.
  \item We propose a sign-preserving anti-singularity regularisation of the
        denominator, which keeps
        it away from zero without discarding its sign or interrupting the
        gradient flow, together with an initialisation that starts the network
        in a stable, almost linear regime.
  \item We describe a vectorised implementation in which the Chebyshev basis
        is evaluated in closed form and the numerator and denominator are
        obtained by tensor contractions, so that the layer runs efficiently on
        GPUs.
  \item We introduce a separable variant of the architecture, following
        the separable PINN framework~\citep{cho2023spinn}. The solution is
        sought as a rank-$R$ expansion
        $u(x,t)\approx\sum_{k=1}^{R}\phi_k(x)\,a_k(t)$, in which two
        independent EAR-ChebyKAN subnetworks produce the spatial and temporal
        factors, and a periodic Fourier embedding of $x$ enforces periodic
        boundary conditions by construction.
  \item We test the model on a broad set of problems: a singular ODE, fast
        linear advection, the viscous Burgers, Allen--Cahn, Korteweg--de Vries
        and nonlinear Schr\"odinger equations, two-dimensional Helmholtz and
        Poisson problems, a convection-dominated boundary-layer problem, an
        anisotropic diffusion--reaction problem and the incompressible
        Navier--Stokes equations.
\end{itemize}

We deliberately evaluate the architecture in a static setting, that is,
unless stated otherwise, without adaptive resampling, without residual-based
attention and without any Runge--Kutta structure in time. The aim is to measure
what the approximating function alone can achieve. In this setting the model
reaches a relative $L^2$ error of $1.26\times10^{-3}$ on the Burgers equation
and $2.12\times10^{-2}$ on the Allen--Cahn equation, values comparable to, and
for Burgers lower than, those reported for adaptive PINN and PIKAN training
strategies~\citep{jaxkan2024,adaptivepinn2024}. The experiments also show the
limits of the approach. For fast advection, a generic space--time network
gives only modest accuracy, whereas the separable variant, which builds the
structure of the problem into the ansatz, lowers the error by more than three
orders of magnitude. Finally, the architecture combines well with adaptive
loss balancing, which improves the Helmholtz result by an order of magnitude.

The rest of the paper is organised as follows. Section~2 recalls the necessary background on classical
orthogonal polynomials, with emphasis on Chebyshev polynomials, on Pad\'e
approximation and on Kolmogorov--Arnold networks. Section~3 presents the
EAR-ChebyKAN layer, its mathematical formulation and its implementation.
Section~4 reports the numerical experiments and compares our results with
representative methods from the literature. Section~5 concludes and outlines
directions for future work.

\section{Mathematical foundations}

\subsection{Classical Continuous Orthogonal Polynomials}

\noindent Let $(a,b)\subset\mathbb{R}$ be an interval (possibly unbounded) and
let $w:(a,b)\to[0,\infty)$ be continuous and $C^1$ on $(a,b)$. If $(a,b)$ is unbounded, we further require that the {\it moments}
\begin{equation*}
\mu_n = \int_{a}^{b}x^nw(x)dx,\quad n =0,1,2,\ldots
\end{equation*}
are all finite. \\
Let $\mathcal{P}$ be the vector space of polynomials with complex coefficients. A polynomial\index{Polynomials} sequence $\{P_n\}_{n\geq 0}$ in $\mathcal{P}$ is called a polynomial set precisely when $\deg P_n = n$ for every nonnegative integer $n$. \\
If $\{P_n\}_{n\geq 0}$ is a polynomial set satisfying
\begin{equation}
\int_{a}^{b}P_m(x)P_n(x)w(x)dx = 0,\quad\textrm{for}\;\; m\neq n,
\end{equation}
then $\{P_n\}_{n\geq 0}$ is called an {\sl orthogonal polynomial sequence} with respect to the {\sl weight function} $w$ on $(a,b)$. \\
A polynomial set

\begin{equation}\label{cop1}
y(x)=p_n(x)=k_nx^n+\dots \quad (n\in\N_0=\{0,1,2,\dots\},\;\;k_n\neq 0)
\end{equation}
is a family of {\sl classical continuous orthogonal polynomials} if it solves a differential equation of the form

\begin{equation}
\sigma (x) y''(x)+\tau(x)y'(x)+\lambda_n y(x)=0,
\end{equation}
where $\sigma(x)=ax^2+bx+c$ is a polynomial of degree at most two and $\tau(x)=dx+e$ is a polynomial of degree one with $d\neq 0$. The function $w$ is the non-negative solution on $(a,b)$ of the Pearson equation
\[\dfrac{d}{dx}(\sigma(x)w(x))=\tau(x)w(x).\]
Up to a linear change of variable, they admit the following classification (see e.g. \cite{KLS}, \cite{Koepf-Schmersau2}):
\begin{description}
\item[(a)] The Jacobi polynomials {\cite[P.\ 216]{KLS}}
\[P_n^{(\alpha,\beta)}(x)=\frac{(\alpha+1)_n}{n!}\hypergeom{2}{1}{-n,n+\alpha+\beta+1}{\alpha+1}{\dfrac{1-x}{2}}.\]
\item[(b)] The Laguerre polynomials \cite[P.\ 241]{KLS}
\[L_n^{(\alpha)}(x)=\frac{(\alpha+1)_n}{n!} \hypergeom{1}{1}{-n}{\alpha+1}{x}.\]
\item[(c)] The Hermite polynomials \cite[P.\ 250]{KLS}
\[H_n(x)=(2x)^n \hypergeom{2}{0}{-\frac{n}{2},-\frac{n-1}{2}}{-}{-\frac{1}{x^2}}.\]
\item[(d)] The Bessel polynomials \cite[P.\ 244]{KLS}
\[B_n^{(\alpha)}(x)=\hypergeom{2}{0}{-n,n+\alpha+1}{-}{-\frac{x}{2}}.\]
\end{description}
Here $_r F_s$ denotes the hypergeometric series
\[\hypergeom{r}{s}{a_1,\cdots,a_r}{b_1,\cdots,b_s}{z}:=\sum\limits_{n=0}^{\infty}\frac{(a_1,\cdots,a_r)_n}{(b_1,\cdots,b_s)_n}\frac{z^n}{n!},\]
where
\[(a_1,\dots,a_r)_n=(a_1)_n\cdots (a_r)_n\]
with $(a)_n$ the Pochhammer symbol (or shifted factorial) defined by
\[(a)_0:=1\quad\textrm{and}\quad (a)_n=a(a+1)(a+2)\cdots(a+n-1), \quad \textcolor{black}{a\neq 0}\quad n=1,2,3,\dots\;.\]
The Chebyshev polynomials of the first kind are a special case of the Jacobi polynomials, corresponding to $\alpha = \beta = -\dfrac{1}{2}$, and are denoted by
\[T_n(x) = \dfrac{P^{\left(-\frac{1}{2},-\frac{1}{2} \right)}(x)}{P^{\left(-\frac{1}{2},-\frac{1}{2} \right)}(1)} = \hypergeom{2}{1}{-n,n}{\frac{1}{2}}{\dfrac{1-x}{2}}.\]
These polynomials can be expressed in terms of the ordinary cosine function as
\begin{equation}\label{eq1}
T_n(x) = \cos(n\theta),\quad x = \cos(\theta).
\end{equation}
The first few Chebyshev polynomials follow directly from \eqref{eq1},
\begin{multline}
T_0(x) =1,\quad T_1(x) = x,\quad T_2(x) = 2x^2-1,
T_3(x) = 4x^3-3x,\quad T_4(x) = 8x^4-8x^2+1,\ldots
\end{multline}
In practice, working out each $T_n(x)$ directly from \eqref{eq1} is neither convenient nor efficient. Instead, combining the trigonometric identity
\[\cos n\theta+\cos(n-2)\theta = 2\cos\theta\cos(n-1)\theta\]
with \eqref{eq1} yields the fundamental recurrence relation
\begin{equation}\label{eq2a}
T_n(x) = 2xT_{n-1}(x)-T_{n-2}(x),\;\; n=2,3,\ldots,
\end{equation}
with the initial conditions
\begin{equation}\label{eq2b}
T_0(x) = 1,\quad T_1(x) = x.
\end{equation}
Together, \eqref{eq2a} and \eqref{eq2b} generate the polynomials $\{T_n(x)\}$ very efficiently. \\
The Chebyshev polynomials of the first kind play a central role in polynomial approximation. Their strength on a finite interval does not come from a single property but from a combination of several: orthogonality, a deep link with best uniform approximation, and very favorable numerical behavior. Their most striking feature is the minimax property. Among all monic polynomials of degree $n$,
$$ 2^{1-n}T_n(x) $$
has the smallest possible maximum on $[-1,1]$,
$$ \min_{\substack{p\in\mathbb P_n\\ p(x)=x^n+\cdots}} \|p\|_{\infty}^{[-1,1]} = 2^{1-n}. $$
In other words, scaled Chebyshev polynomials are optimal in the uniform norm, which is why they arise naturally wherever minimax approximation is involved. More generally, the best approximation $p_n^*\in\mathbb P_n$ to a continuous function $f$ is characterized by the equioscillation theorem: the error $f-p_n^*$ attains its maximal absolute value at no fewer than $n+2$ points, with alternating signs.

\noindent Another key ingredient is the Chebyshev expansion
$$ f(x)\sim \sum_{k=0}^{\infty} a_kT_k(x). $$
The coefficients $a_k$ directly encode how well $f$ can be approximated. When $f$ is smooth they decay rapidly, giving high-order algebraic convergence; when $f$ is analytic in a region containing $[-1,1]$, the decay is geometric. The truncated series
$$ p_n(x)=\sum_{k=0}^{n}a_kT_k(x) $$
then converges geometrically to $f$, and under the same analyticity assumption this fast convergence carries over to derivatives. This is one reason Chebyshev spectral methods are so efficient.

\noindent Chebyshev polynomials also settle the interpolation problem. The Chebyshev nodes
$$ x_j=\cos\left(\frac{j\pi}{n}\right),\qquad j=0,\ldots,n, $$
cluster near the endpoints and, unlike a uniform grid, avoid Runge's phenomenon. The resulting interpolant is stable in the uniform norm, with a Lebesgue constant that grows only logarithmically,
$$ \Lambda_n=O(\log n). $$

\noindent In fact, Chebyshev interpolation is near-best: its error exceeds that of the optimal polynomial by only a logarithmic factor,
$$ \|f-I_nf\|_\infty \leq (1+\Lambda_n)\, \inf_{p\in\mathbb P_n}\|f-p\|_\infty . $$
So while $I_n f$ is not the minimax approximant itself, it is nearly as good and much cheaper to compute.

\noindent Taken together --- extremality, near-optimality in the uniform norm, stable interpolation, fast decay of the coefficients, and spectral convergence for analytic functions --- these properties account for the effectiveness of Chebyshev polynomials in approximation theory and in numerical PDEs.

\subsection{Pade approximation}

\noindent Pad\'e approximation is the natural rational extension of polynomial approximation. Instead of a single polynomial, one uses a ratio of two polynomials. Starting from a formal power series
$$ f(x)=\sum_{k=0}^{\infty}c_kx^k, $$
the Pad\'e approximant of order $[L/M]$ is the rational function
$$ [L/M]_f(x)=\frac{P_L(x)}{Q_M(x)}, $$
with $P_L\in\mathbb P_L$, $Q_M\in\mathbb P_M$, normalized by $Q_M(0)=1$, and chosen so that \cite{baker,baker96}
$$ Q_M(x)f(x)-P_L(x)=O\left(x^{L+M+1}\right). $$
In other words, the Taylor series of $[L/M]_f$ agrees with that of $f$ up to order $L+M$. Compared with a polynomial of similar degree, the denominator adds extra degrees of freedom, letting the approximant capture non-polynomial features much more efficiently -- poles and other singularities in particular.\\

\noindent All approximants $[L/M]$ can be arranged in the Pad\'e table, whose most studied sequences are the diagonal $[n/n]$ and near-diagonal $[n+k/n]$ approximants. The main appeal of Pad\'e approximation is that these rationals can converge considerably faster than the original truncated series. They may remain useful well beyond the disk of convergence of the power series and can accelerate convergence inside it. The convergence theory is quite well understood for important classes, notably meromorphic and Stieltjes functions.\\

\noindent From the approximation standpoint, the gain lies in the greater flexibility of rational functions. A polynomial is limited to its coefficients and its degree, while a rational function can also place zeros and poles through its numerator and denominator. This makes rational approximants attractive when $f$ varies rapidly, exhibits boundary layers, or has nearby singularities: the denominator can account for features that would otherwise require a very high polynomial degree, and therefore gives a more economical representation.\\

\noindent The construction is not restricted to Taylor series: rational approximants can be built from expansions in other bases, including orthogonal polynomials. This matters in particular when the starting point is a Chebyshev expansion. Chebyshev series are known for their excellent approximation and stability properties, and rationalizing them preserves the benefits of the Chebyshev basis while adding the flexibility of a denominator. The resulting framework is usually called Chebyshev--Pad\'e approximation, or more generally rational approximation based on orthogonal expansions. The interplay between Pad\'e and Chebyshev approximation has been studied extensively.\\

\noindent More concretely, if
$$ f(x)\approx \sum_{k=0}^{N}a_kT_k(x) $$
is a truncated Chebyshev representation, it is natural to seek a rational approximation of the form
$$ R_{L,M}(x)= \frac{\displaystyle\sum_{k=0}^{L}p_kT_k(x)}
                    {\displaystyle\sum_{k=0}^{M}q_kT_k(x)}, $$
with a suitable normalization of the denominator. The coefficients are then fixed by requiring the residual of the rational approximation to vanish to a prescribed order in the chosen basis. This gives a systematic way to move beyond a purely polynomial Chebyshev approximation while keeping the structure of the original expansion. The relationship between Pad\'e and Chebyshev rational approximation, including convergence and possible degeneracies, has been discussed in detail by Trefethen and Gutknecht \cite{trefethen85}.

\subsection{Kolmogorov-Arnold Networks}

\noindent The finite element method has long dominated computational science, but it struggles to assimilate measured data. Neural networks assimilate data naturally, yet conventional multilayer perceptrons (MLPs) are black boxes: they demand large amounts of data and fail to respect physical laws. In 1957, Andrey Kolmogorov and Vladimir Arnold proved a remarkable representation theorem for multivariate continuous functions \citep{arnold1957,kolmogorov1957}. The Kolmogorov-Arnold (KA) theorem states that every continuous function of several variables admits an exact representation as a finite composition and superposition of continuous univariate functions, thereby settling Hilbert's 13th problem, posed in 1900. More precisely,
\begin{equation}
f(x_1,\dots,x_n)=\sum_{q=0}^{2n}\Phi_q\Big(\sum_{p=1}^n\phi_{q,p}(x_p)\Big)\label{eq:KA}
\end{equation}
where $\Phi_q$ and $\phi_{q,p}$ are continuous univariate functions. This viewpoint suggests a different way to think about neural networks: place the nonlinearity on the connections between neurons instead of fixing an activation at each node. Following this idea, Liu et al. introduced Kolmogorov--Arnold Networks (KANs) as an alternative to standard multilayer perceptrons (MLPs) (see \cite{liu} and the references therein).\\

\noindent The difference from an MLP is easy to see. In an MLP, each edge carries a scalar weight and a fixed nonlinearity is applied at the neuron; in a KAN, each edge carries a learnable univariate function. In the original construction these functions are parametrized by B-splines, so a KAN layer is not a matrix of linear weights but a matrix of trainable one-dimensional functions. This is attractive for scientific computing: the learned functions can be plotted and inspected directly, which can make the model more interpretable and help uncover an underlying mathematical relationship. The original KAN paper reported results competitive with MLPs on function approximation and PDE problems, sometimes better, and in some cases with substantially smaller networks.\\

\noindent The choice of basis for the edge functions matters a great deal, however. B-splines are the original choice, but many alternatives have since been proposed to improve efficiency, accuracy, or representational power. \citep{fastkan2024} FastKAN and other RBF-based variants replace splines with radial basis functions to cut the cost, while Wav-KAN \citep{wavkan2024} uses wavelets for localized multiscale representations. Fourier-based\citep{fkan2024} and polynomial-based KANs have also appeared. Chebyshev-KAN, in particular, replaces splines with Chebyshev expansions to exploit their excellent approximation and numerical properties \citep{chebkan2024}. All this shows that KAN is not tied to B-splines: the basis is a design choice that can be adapted to the task at hand.\\

\noindent Combining KANs with physics-informed learning was a natural step. In a standard physics-informed neural network (PINN), an MLP approximates the unknown PDE solution while the PDE, boundary and initial conditions enter the loss. Replacing the MLP with a KAN yields a physics-informed KAN, known under various names such as KINN, PIKAN or KA-PINN. Wang et al. introduced a Kolmogorov--Arnold-informed network for forward and inverse problems, studying strong-form, energy-form and inverse formulations\citep{kinn2024}. Their experiments showed that KAN-based models can improve accuracy and convergence on several problems, though not uniformly, in particular on more complex geometries. Other works have since explored KAN-based PINNs for fluid dynamics and other PDEs.\\

\noindent For the present work, the most relevant development is the Chebyshev-based physics-informed KAN. Guo et al. proposed ChebPIKAN\citep{chebpikan2024}, in which Chebyshev polynomials replace the spline basis. On several PDE benchmarks, combining a Chebyshev representation with physical constraints improved accuracy and extrapolation over the original spline KAN. Scaling strategies for Chebyshev-based PIKANs have also been investigated recently, in particular for oscillatory problems on large domains.\\

\noindent All these results point to the same conclusion: the basis chosen for the trainable univariate functions is central to what a physics-informed KAN can approximate. Chebyshev polynomials have excellent properties, but a purely polynomial basis can still demand a high degree when the solution exhibits singularities, sharp gradients, poles or other non-polynomial features. This is the motivation for the present work: we enrich the Chebyshev representation with Pad\'e rational approximation. Combining the stability and near-minimax properties of Chebyshev polynomials with the extra flexibility of a rational denominator, the proposed Chebyshev--Pad\'e KAN aims to provide a more expressive basis for the trainable edge functions while keeping the physics-informed structure of the network.

\section{Model description and optimization technique}

\noindent Stiff PDE solvers are plagued by gradient instability and spectral 
rigidity. To counter these problems we introduce the 
\textbf{Edge-Adaptive Rational ChebyKAN (EAR-ChebyKAN) layer}, which combines 
the universal representation power of the Kolmogorov-Arnold theorem with the 
compact expressive power of rational Chebyshev-Pad\'{e} expansions, free from 
the constraints of fixed orthogonal bases.

\noindent At the center of the construction lies a learnable hyperbolic 
normalization, parameterized by $\tanh((x-\mu)/\theta)$, that re-centers and 
re-scales the spectral support through gradient descent. Jointly optimizing 
the center $\mu$ and the scale $\theta$ turns a rigid spectral basis into a 
localized, adaptive approximator that captures sharp transitions and localized 
features with spectral accuracy.

\noindent Local adaptivity combined with global stability makes EAR-ChebyKAN 
a principled answer to the instabilities that afflict conventional 
architectures. This section gives the complete mathematical formalization, 
from the adaptive mapping to the rational projection, together with its 
efficient tensor-level implementation.

\subsection{Mathematical formalism}

\subsubsection{Normalization and Spectral Domain Protection}

\noindent Chebyshev polynomials of the first kind,
$$ T_k(\xi) = \cos(k \arccos(\xi)),\;\; k=0,1,2,\ldots $$
are defined only on $[-1,1]$. Any input $\xi$ outside this interval makes 
$\arccos(\xi)$ undefined (NaN), which breaks training.
\noindent The usual approach fixes the mapping from the physical input $x \in [a,b]$ to the canonical spectral domain $\xi \in [-1,1]$ a priori, typically through 
an affine normalization $\xi = 2(x-a)/(b-a)-1$. Following recent work on the 
optimization of hyperparameters of orthogonal functions for the numerical solution  of differential equations (see \cite{mostajeran2025}), we remove this rigidity by making the normalization 
itself learnable.

\subsubsection{Parametric Hyperbolic Mapping}

\noindent We introduce a nonlinear, differentiable mapping that keeps 
$\xi \in (-1,1)$ by construction:

\begin{equation}
\xi = \tanh\left(\frac{x - \mu}{\theta}\right), \quad \theta > 0 \label{eq:map}
\end{equation}
where $\mu$ and $\theta$ are trainable parameters:
\begin{itemize}
    \item $\mu$ is a learnable spatial shift: it moves the region of highest 
    spectral sensitivity of the network toward the critical zones of the PDE 
    (e.g., boundary layers, shocks).
    \item $\theta$ is a learnable dilation/compression factor: small values 
    of $\theta$ compress the input locally and act as a magnifying 
    glass on sharp gradients, while large values of $\theta$ dilate it. The constraint 
    $\theta>0$ ensures monotonicity and invertibility.
\end{itemize}

\noindent This $\tanh$-based parametrization brings two advantages: (i) it 
strictly enforces the spectral domain constraint, eliminating NaNs without 
clipping, and (ii) it lets the network concentrate its rational Chebyshev 
basis where the solution is most complex, instead of distributing resolution 
uniformly.

\subsubsection{Definition of the architecture}

\noindent
\begin{minipage}{.35\linewidth}
We adopt the following architecture for our Rational Chebyshev KAN, where $T_k$, $k=0,1,\ldots, N$ are the Chebyshev Polynomials,
\[N_i = \sum_{k=0}^{N}a_{k}^{(i)}T_k,\quad i = 1,2\]
are the numerators and $D_i$ the denominators
\[D_i = \sum_{k=0}^{N}b_{k}^{(i)}T_k,\quad i = 1,2. \] 
\end{minipage}\hfill
\begin{minipage}{.60\linewidth}
\centering
\resizebox{0.95\linewidth}{!}{%
\begin{tikzpicture}[
    node/.style={circle, draw=black, thick, minimum size=0.9cm, text=black, font=\large, fill=blue!15},
    smallnode/.style={circle, draw=black, thick, minimum size=0.8cm, text=black, font=\small, fill=blue!15},
    dot/.style={text=black, font=\Large},
    greenarr/.style={-{Stealth}, thick, draw=black!80!white},
    yellowarr/.style={-{Stealth}, thick, draw=red!80!black},
    whitearr/.style={-{Stealth}, thick, draw=black},
    labelG/.style={text=black!80!white, font=\small, pos=0.4, sloped,xshift=2pt},
    labelY/.style={text=red!80!black, font=\small, pos=0.24, sloped, xshift=2pt},
]
\node[node] (x1) at (-6,2.5) {$x_1$};
\node[node] (x2) at (-6,-2.5) {$x_2$};
\node[node] (T0) at (0,5.5) {$T_0$};
\node[node] (T1) at (0,3.) {$T_1$};
\node[dot] at (0,1.8) {$\vdots$};
\node[node] (TN) at (0,0.3) {$T_N$};
\node[node] (P0) at (0,-1.5) {$T_0$};
\node[node] (P1) at (0,-3.6) {$T_1$};
\node[dot] at (0,-4.6) {$\vdots$};
\node[node] (PN) at (0,-6.) {$T_N$};
\node[smallnode] (N1) at (4.5,3.8) {$N_1$};
\node[smallnode] (D1) at (4.5,1.2) {$D_1$};
\node[smallnode] (N2) at (4.5,-0.8) {$N_2$};
\node[smallnode] (D2) at (4.5,-3.5) {$D_2$};
\node[smallnode] (R1) at (7.2,2.2) {$R_1$};
\node[smallnode] (R2) at (7.2,-2.2) {$R_2$};
\node[node] (Y1) at (10,0) {$Y$};
\draw[greenarr] (x1) -- node[labelG, above] {$a^{(1)}_0$} (T0);
\draw[greenarr] (x1) -- node[labelG, above] {$a^{(1)}_1$} (T1);
\draw[greenarr] (x1) -- node[labelG, above] {$a^{(1)}_N$} (TN);
\draw[greenarr] (x1) -- node[labelG, above] {$b^{(1)}_0$} (P0);
\draw[greenarr] (x1) -- node[labelG, above] {$b^{(1)}_1$} (P1);
\draw[greenarr] (x1) -- node[labelG, above] {$b^{(1)}_N$} (PN);
\draw[yellowarr] (x2) -- node[labelY, above] {$a^{(2)}_0$} (T0);
\draw[yellowarr] (x2) -- node[labelY, below] {$a^{(2)}_1$} (T1);
\draw[yellowarr] (x2) -- node[labelY, below] {$a^{(2)}_N$} (TN);
\draw[yellowarr] (x2) -- node[labelY, below] {$b^{(2)}_0$} (P0);
\draw[yellowarr] (x2) -- node[labelY, below] {$b^{(2)}_1$} (P1);
\draw[yellowarr] (x2) -- node[labelY, below] {$b^{(2)}_N$} (PN);
\draw[greenarr] (T0) -- (N1); \draw[greenarr] (T1) -- (N1); \draw[greenarr] (TN) -- (N1);
\draw[yellowarr] (T0) -- (N2); \draw[yellowarr] (T1) -- (N2); \draw[yellowarr] (TN) -- (N2);
\draw[greenarr] (P0) -- (D1); \draw[greenarr] (P1) -- (D1); \draw[greenarr] (PN) -- (D1);
\draw[yellowarr] (P0) -- (D2); \draw[yellowarr] (P1) -- (D2); \draw[yellowarr] (PN) -- (D2);
\draw[greenarr] (N1) -- (R1); \draw[greenarr] (D1) -- (R1);
\draw[yellowarr] (N2) -- (R2); \draw[yellowarr] (D2) -- (R2);
\draw[whitearr] (R1) -- (Y1); \draw[whitearr] (R2) -- (Y1);
\end{tikzpicture}
}

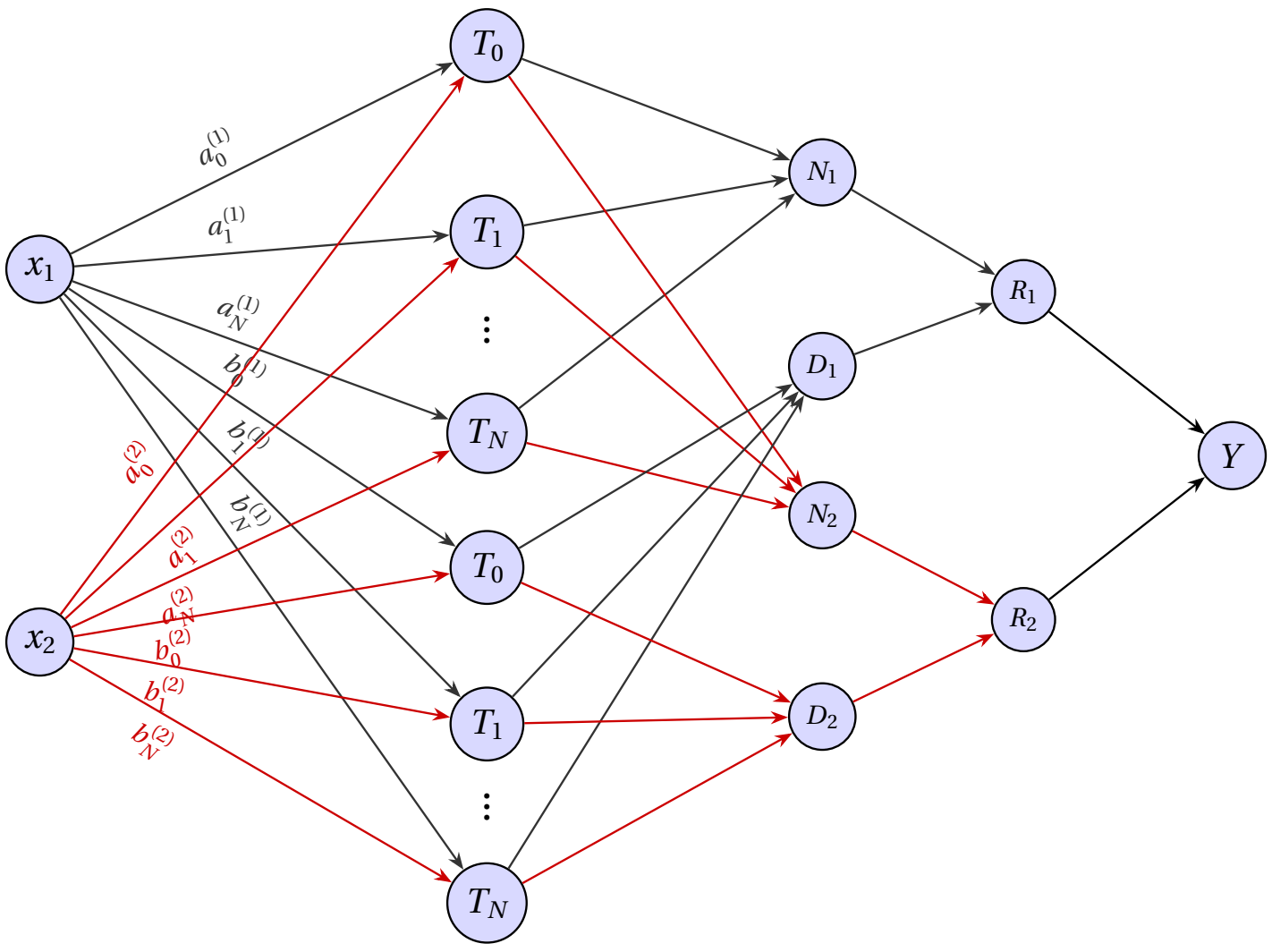
\captionof{figure}{Architecture of the Rational Chebyshev KAN layer.}
\label{fig:rational-cheb-kan}
\end{minipage}
\vspace*{.3cm}

\noindent The edge functions $R_i$ are then defined as 
\[R_i(x_i) = \dfrac{N_i(x_i)}{D_i(x_i)},\quad i = 1,2\]
and 
\[Y(x_1,x_2) = R_1(x_1)+R_2(x_2).\]

\subsubsection{Backpropagation and Gradient Flow}

\noindent Since $\mu$ and $\theta$ belong to the PyTorch computational graph, 
the optimizer adapts the geometry of the spectral basis while training. The 
mapping $\xi = \tanh((x-\mu)/\theta)$ is fully differentiable, so gradients 
reach both the translation and the dilation parameters.

\noindent Let $\phi(x) = \sum_{n=0}^{N} c_n T_n(\xi)$ be a single Chebyshev-KAN edge 
function with $\xi = \tanh((x-\mu)/\theta)$. The analytical sensitivities are:

\begin{equation}
\frac{\partial \phi}{\partial \mu} = \sum_{n=0}^{N} c_n \frac{\partial T_n}{\partial \xi} \cdot \left( -\frac{1}{\theta} \operatorname{sech}^2\left(\frac{x-\mu}{\theta}\right) \right) \label{eq:dmu}
\end{equation}

\begin{equation}
\frac{\partial \phi}{\partial \theta} = \sum_{n=0}^{N} c_n \frac{\partial T_n}{\partial \xi} \cdot \left( -\frac{x-\mu}{\theta^2} \operatorname{sech}^2\left(\frac{x-\mu}{\theta}\right) \right) \label{eq:dtheta}
\end{equation}

\noindent This formulation matters because the edge function is a ratio of 
two Chebyshev-KAN polynomials with different weights---a Pad\'e-Chebyshev 
form $R(x) = \dfrac{P(\xi)}{Q(\xi)}$. The denominator $Q$ calls for careful 
gradient control, and the $\operatorname{sech}^2$ term naturally bounds the 
gradients of $\mu$ and $\theta$, preventing blow-up as $\theta \to 0$ and 
stabilizing the optimization of the rational form.

\subsubsection{Vectorized Evaluation of the Orthogonal Basis}

\noindent To avoid the sequential dependency of the recurrence relation 
$T_{k+1}(\xi)=2\xi T_k(\xi)-T_{k-1}(\xi)$, we evaluate the Chebyshev basis in 
explicit vectorized form:
\begin{equation}
T_{b,i,k} = \cos\left(k \cdot \arccos(\tilde{x}_{b,i})\right), \quad \forall k \in \{0,1,\dots,d\} \label{eq:chebvec}
\end{equation}
where $b \in \{1,\dots,B\}$ is the batch index and 
$i \in \{1,\dots,d_{\text{in}}\}$ is the input dimension index. 
$\tilde{x}_{b,i} = \tanh((x_{b,i}-\mu_i)/\theta_i)$ denotes the mapped input, 
already confined to $(-1,1)$.

\noindent This closed form computes all degrees $k=0\dots d$ in parallel 
through broadcasting, with no loop over $k$. It runs natively on GPU, 
composes with automatic differentiation, and avoids the error accumulation 
of the recurrent form at high $d$.

\subsubsection{Tensorial Contraction (Einsum)}

\noindent Let $W^P \in \mathbb{R}^{d_{\text{out}} \times d_{\text{in}} \times (d+1)}$ and 
$W^Q \in \mathbb{R}^{d_{\text{out}} \times d_{\text{in}} \times (d+1)}$ be the 
learnable parameter tensors of the numerator and the denominator, respectively.

\noindent The numerator $P$ and the denominator $Q$ are computed together 
through a single tensor contraction over the polynomial degree:
\begin{equation}
P_{b,o,i} = \sum_{k=0}^{d} T_{b,i,k} \cdot W^P_{o,i,k} \label{eq:num}
\end{equation}
\begin{equation}
Q_{b,o,i} = \sum_{k=0}^{d} T_{b,i,k} \cdot W^Q_{o,i,k} \label{eq:den}
\end{equation}
where $b$ is the batch index, $o$ the output dimension, $i$ the input 
dimension, and $k$ the Chebyshev degree. In practice this is a single 
\texttt{einsum} operation: \texttt{bik, oik -> boi}, which runs efficiently 
on GPU and avoids explicit Python loops.

\noindent The model thus keeps two independent sets of learnable coefficients, $W^P_{o,i,k}$ 
for the numerator and $W^Q_{o,i,k}$ for the denominator. This extends the 
existing Chebyshev-KAN architecture 
``Chebyshev Polynomial-Based Kolmogorov-Arnold Networks: An Efficient 
Architecture for Nonlinear Function Approximation'' by replacing the single 
polynomial $P$ with the rational form $R = P/Q$.

\subsubsection{Sign-Preserving Anti-Singularity Regularization}

\noindent To prevent division by zero without breaking the automatic 
differentiation graph, the denominator $Q$ passes through a sign-preserving 
projection operator $\mathcal{S}_{\epsilon}$:

\begin{equation}
Q^{\text{sec}}_{b,o,i} = \mathcal{S}_{\epsilon}(Q_{b,o,i}) = 
\begin{cases}
Q_{b,o,i}, & \text{if } |Q_{b,o,i}| \geq \epsilon \\
\operatorname{sign}(Q_{b,o,i}) \cdot \epsilon, & \text{otherwise}
\end{cases} \label{eq:qsec}
\end{equation}
where $\epsilon = 10^{-4}$.

\noindent Simple clipping $Q \leftarrow \max(|Q|,\epsilon)$ would erase the 
sign information; this operator preserves $\operatorname{sign}(Q)$ and stays 
differentiable almost everywhere (non-differentiable only at $|Q|=\epsilon$). 
It guarantees $|Q^{\text{sec}}_{b,o,i}| \geq \epsilon$ for all entries, so 
the rational evaluation $R = P / Q^{\text{sec}}$ remains numerically stable 
while gradients still reach $W^Q$.

\subsubsection{Spatial aggregation}

\noindent The output $y_{b,o}$ of output channel $o \in \{1,\dots,d_{\text{out}}\}$ 
is then the sum of the rational components over all input dimensions:
\begin{equation}
y_{b,o} = \sum_{i=1}^{d_{\text{in}}} \frac{P_{b,o,i}}{Q^{\text{sec}}_{b,o,i}} \label{eq:agg}
\end{equation}
This sum mirrors the outer sum of the Kolmogorov-Arnold 
representation theorem \eqref{eq:KA}: each inner term $R_{b,o,i}=P_{b,o,i}/Q^{\text{sec}}_{b,o,i}$ 
plays the role of a learnable univariate function $\phi_{q,p}(x_p)$, here 
realized as a Pad\'e-Chebyshev rational. The total $y_{b,o}$ is thus a sum 
of $d_{\text{in}}$ adaptive ridge functions; dividing by the regularized 
denominator $Q^{\text{sec}}$ gives extra expressivity for functions with 
poles, sharp gradients, and near-singular behavior, beyond what a purely 
polynomial Chebyshev-KAN edge can capture.

\subsubsection{Special Initialization}

\noindent To keep the optimization locally convex at the start and avoid early 
singularities of the rational form, we initialize the weights as follows:

\begin{equation}
W^P_{o,i,k} \sim \mathcal{N}(0, \sigma^2) \quad \text{with} \quad \sigma = \frac{1}{d_{\text{in}}(d+1)} \label{eq:initP}
\end{equation}
\begin{equation}
W^Q_{o,i,k} \sim \mathcal{N}(0, \sigma^2) \quad \text{with} \quad \sigma = \frac{1}{d_{\text{in}}(d+1)} \label{eq:initQ}
\end{equation}
where:
\begin{itemize}
    \item $W^P_{o,i,k}$, $W^Q_{o,i,k}$ are the trainable coefficients of the 
    Chebyshev polynomial for the numerator and denominator, respectively.
    \item $\mathcal{N}(0,\sigma^2)$ denotes a normal distribution with zero mean 
    and variance $\sigma^2$.
    \item $d_{\text{in}}$ is the input dimension of the layer (\texttt{input\_dim}).
    \item $d$ is the maximum degree of the Chebyshev polynomial (\texttt{degree}).
\end{itemize}
With this initialization, $\mathbb{E}[P_{b,o,i}] \approx 0$ and 
$\mathbb{E}[Q_{b,o,i}] \approx 0$ with small variance at step 0, so 
$Q^{\text{sec}}_{b,o,i} \approx \pm \epsilon$ and the ratio $P/Q^{\text{sec}}$ 
starts near zero. The factor $1/[d_{\text{in}}(d+1)]$ is a Xavier-type scaling: 
it normalizes the variance by the fan-in ($d_{\text{in}}$ input dimensions times 
$d+1$ polynomial coefficients), which prevents gradient explosion in \eqref{eq:agg} when 
$d_{\text{in}}$ or $d$ is large and keeps the model in a stable, 
almost-linear regime at the start of training.

\subsection{Algorithm and implementation}

\subsubsection{Global Architecture: EdgeAdaptiveRationalChebyKANLayer}

\noindent The full network stacks three \texttt{AdaptiveRationalKANLayer} layers in cascade:

\begin{equation}
\mathbf{x} \in \mathbb{R}^{2} \xrightarrow[\text{Degree 8}]{\text{Layer 1}} \mathbf{h}_1 \in \mathbb{R}^{12} \xrightarrow[\text{Degree 4}]{\text{Layer 2}} \mathbf{h}_2 \in \mathbb{R}^{8} \xrightarrow[\text{Degree 2}]{\text{Layer 3}} y \in \mathbb{R}^{1} \label{eq:cascade}
\end{equation}

\noindent The decreasing degree schedule $8 \rightarrow 4 \rightarrow 2$ 
implements a coarse-to-fine principle: the first layer captures 
high-frequency variations with a rich Chebyshev basis, while deeper layers 
refine the representation with lower-degree, more stable rationals.
\begin{table}[h!]
\centering
\caption{Specifications of the EAR-ChebyKAN topology}
\label{tab:adrckan}
\begin{tabular}{lccc}
\toprule
\textbf{Layer} & \textbf{Dimensions ($d_{\text{in}} \rightarrow d_{\text{out}}$)} & \textbf{Degree ($d$)} & \textbf{Parameters $W^P, W^Q$} \\
\midrule
Layer 1 & $2 \rightarrow 12$ & 8 & $2 \times (12 \times 2 \times 9) = 432$ \\
Layer 2 & $12 \rightarrow 8$ & 4 & $2 \times (8 \times 12 \times 5) = 960$ \\
Layer 3 & $8 \rightarrow 1$ & 2 & $2 \times (1 \times 8 \times 3) = 48$ \\
\bottomrule
\end{tabular}
\end{table}

\noindent The Chebyshev coefficients amount to 1,440 learnable parameters in 
total. Each layer also holds $2 \times d_{\text{in}}$ parameters for the 
adaptive mapping $(\mu, \theta)$, i.e., $\mu_i, \theta_i$ per input dimension.

\subsubsection{Forward Propagation Algorithm}

\begin{algorithm}[H]
\caption{Forward pass of an \texttt{AdaptiveRationalKANLayer}}
\label{alg:forward}
\begin{algorithmic}[1]
\Require Input tensor $\mathbf{x} \in \mathbb{R}^{B \times d_{\text{in}}}$, Degree $d$, Threshold $\epsilon = 10^{-4}$, $\mu, \theta$
\Ensure Output tensor $\mathbf{y} \in \mathbb{R}^{B \times d_{\text{out}}}$
\State $\mathbf{x}_{\text{scaled}} \leftarrow \text{clamp}(\tanh(\frac{\mathbf{x}-\mu}{\theta}), -0.999999, 0.999999)$
\State $\boldsymbol{\theta} \leftarrow \arccos(\mathbf{x}_{\text{scaled}})$ \Comment{Shape: $[B, d_{\text{in}}]$}
\State $\mathbf{k} \leftarrow [0, 1, 2, \dots, d]$ \Comment{Shape: $[d+1]$}
\State $\mathbf{T} \leftarrow \cos(\boldsymbol{\theta} \otimes \mathbf{k})$ \Comment{Chebyshev Basis, Shape: $[B, d_{\text{in}}, d+1]$}
\State $\mathbf{P} \leftarrow \text{einsum}('bik, oik \rightarrow boi', \mathbf{T}, W^P)$ \Comment{Shape: $[B, d_{\text{out}}, d_{\text{in}}]$}
\State $\mathbf{Q} \leftarrow \text{einsum}('bik, oik \rightarrow boi', \mathbf{T}, W^Q)$ \Comment{Shape: $[B, d_{\text{out}}, d_{\text{in}}]$}
\State $\mathbf{Q}_{\text{sec}} \leftarrow \text{where}(|\mathbf{Q}| \geq \epsilon, \mathbf{Q}, \text{sign}(\mathbf{Q}) \cdot \epsilon)$
\State $\mathbf{R} \leftarrow \mathbf{P} / \mathbf{Q}_{\text{sec}}$
\State $\mathbf{y} \leftarrow \sum_{i=1}^{d_{\text{in}}} \mathbf{R}[:,:,i]$ \Comment{Sum over input dimension}
\State \Return $\mathbf{y}$
\end{algorithmic}
\end{algorithm}

\noindent The EAR-ChebyKAN architecture is designed for theoretical and 
numerical stability beyond what conventional KAN variants achieve. Combining 
the sign-preserving regularization of the denominator with the coarse-to-fine 
degree decay ($8 \rightarrow 4 \rightarrow 2$), the model targets strongly 
nonlinear regimes and stiff differential systems, where polynomial-only KANs 
are prone to Runge-type oscillations and pole-induced instabilities.

\section{Simulations and discussions}

\noindent We report the results obtained with our model in a deliberately
minimal configuration: no adaptive collocation-point strategy such
as residual-based adaptive distribution (RAD)~\citep{wu2023rad} or
residual-based attention (RBA)~\citep{rba2024}, and no implicit
Runge--Kutta (IRK) time-integration scheme of the kind introduced for
physics-informed neural networks (PINNs) by Raissi
\emph{et~al.}~\citep{raissi}, is used.  Approximation of the
various partial differential equations (PDEs) considered here rests
entirely on the proposed architecture and its associated training
mechanism.  This choice isolates the intrinsic capabilities of
the model, with no auxiliary mechanism that could mask or
compensate for its behavior.  What follows is a first, direct
evaluation of the efficiency, accuracy, and generalization
ability of the proposed architecture for the numerical solution of
PDEs.

Accuracy is measured throughout this section by the relative
$L^{2}$ error
\begin{equation}
  E_{L^{2}} \;=\; \frac{\lVert u_{\mathrm{pred}} - u_{\mathrm{exact}}
  \rVert_{2}}{\lVert u_{\mathrm{exact}} \rVert_{2}},
  \label{eq:l2rel}
\end{equation}
computed on a dense evaluation grid against the available analytical or
high-fidelity reference solution.

\subsection{Singular ordinary differential equation}
\label{sec:singular-ode}

\noindent This ODE is a particularly difficult test case because of the singularity of $u'(x) = \frac{1}{2\sqrt{x}}$ as $x \to 0^+$, even though the exact solution $u(x) = \sqrt{x}$ is bounded. Because of this singularity, the model has to reproduce strongly non-smooth behavior near the origin, which a standard MLP usually struggles with. To overcome this challenge, our approach uses a specialized KAN (Kolmogorov--Arnold Network) architecture with 4 layers of 8 neurons and polynomial degrees set to $(8, 4, 4, 4)$. The weights are optimized with the L-BFGS algorithm with a learning rate of $\mathrm{lr} = 1.0$, which gives fast and stable convergence to an accurate minimum. These results show the effectiveness and superiority of this configuration for capturing singular structures: our model reaches a remarkable $L_2$ error of $6.10 \times 10^{-4}$.

\noindent \begin{minipage}{.24\linewidth}
The coupled problem reads
\begin{equation*}
  \begin{cases}
    u'(x) = \dfrac{1}{2\sqrt{x}}, & x \in [0,1],\\[1.2ex]
    u(0) = 0,
  \end{cases}
  \label{eq:singular-ode}
\end{equation*}
whose exact solution is $u(x) = \sqrt{x}$.

\noindent Our model attains a relative $L^{2}$ error
of
\begin{equation}
  E_{L^{2}} = 6.10 \times 10^{-4}.
\end{equation}
\end{minipage}
\hfill
\begin{minipage}{.74\linewidth}
  \centering
  \includegraphics[width=0.90\textwidth]{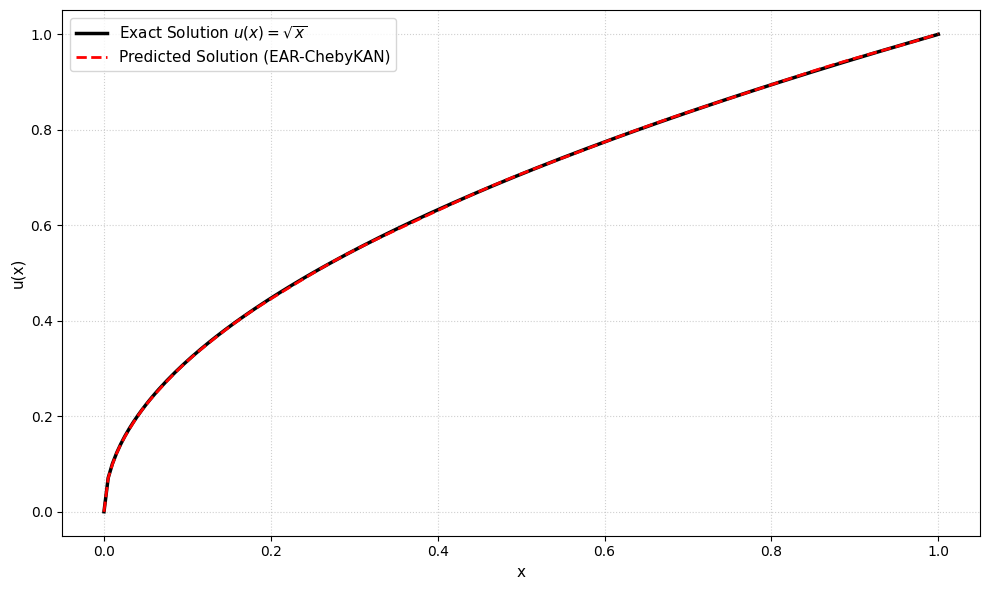}
  \captionof{figure}{Singular ODE~\eqref{eq:singular-ode}: exact
    solution $u(x)=\sqrt{x}$ (solid black) compared with the
    predicted solution (dashed red). Relative $L^{2}$ error:
    $6.10 \times 10^{-4}$.}
  \label{fig:singular-ode}
\end{minipage}

\subsection{Linear advection equation ($c = 50$)}
\label{sec:advection}

\subsubsection{Solution with the EAR-ChebyKAN}
\noindent We consider the pure transport of a wave at high speed.  Fast advection
taxes neural solvers: the solution develops sharp,
rapidly translating features, and tracking them along the
characteristics calls for both expressive approximation
capacity and adequate resolution.

The coupled problem is
\begin{equation}
  \begin{cases}
    \dfrac{\partial u}{\partial t} + 50\,\dfrac{\partial u}{\partial x}
      = 0, & x \in [0, 2\pi],\; t \in [0,1],\\[1.2ex]
    \text{IC:}\quad u(x,0) = \sin(x), & x \in [0,2\pi],\\[0.8ex]
    \text{BC:}\quad u(0,t) = u(2\pi,t), & t > 0,
  \end{cases}
  \label{eq:advection}
\end{equation}
with the analytical solution $u(x,t) = \sin(x - 50t)$ (understood
periodically).

\begin{figure}[htbp]
  \centering
  \includegraphics[width=0.83\textwidth]{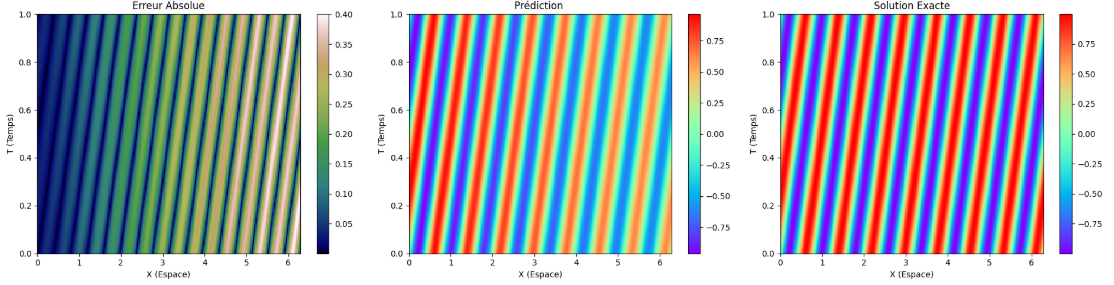}
  \caption{High-speed pure wave transport ($c=50$),
    problem~\eqref{eq:advection}.  Relative $L^{2}$ error:
    $2.09 \times 10^{-1}$.}
  \label{fig:advection-c50}
\end{figure}

\noindent For this demanding test case, the model uses an expressive 4-layer architecture with dimensions $[3, 16, 16, 16, 1]$ and polynomial degrees set to $[8, 8, 8, 4]$. Sampling uses a dense set of $N_c = 15\,000$ interior collocation points, plus $2\,000$ points for the initial condition and 400 points per edge for the periodic boundaries. The results show that the model captures the physical dynamics of the problem without adaptive resampling of the collocation points or adaptive weighting such as RBA (Residual-Based Attention). This suggests that, with enough approximation capacity and an architecture suited to the structure of the problem, PINNs can solve some PDEs efficiently while relying less on extra adaptive mechanisms. In this configuration, the model reaches (Figure \ref{fig:advection-c50}) an $L_2$ error of $2.09 \times 10^{-1}$.

\subsubsection{Solution with the separable EAR-ChebyKAN}

\noindent The high advection coefficient makes this problem numerically challenging. To handle it, we use the Separable-EARChebyKAN architecture, which writes the solution as a rank-$R$ decomposition ($R = 8$) that fully separates space and time:
\begin{equation}
  u(x,t) \approx \sum_{r=1}^{R} X_r(x)\, T_r(t).
\end{equation}
The spatial functions $X_r$ come from a network with layers $[2, 16, 16, 16, 8]$. Its input is the trigonometric encoding $[\sin(x), \cos(x)]$, so periodicity holds exactly and no boundary conditions need to be learned. The temporal functions $T_r$ come from a second network with layers $[1, 16, 16, 16, 8]$.

Both networks are built from Kolmogorov--Arnold layers based on rational Chebyshev functions. These basis functions adapt well to local features of the solution. This helps the model avoid the spectral bias of standard MLPs, as well as the artificial diffusion and spurious (Gibbs) oscillations that strong advection usually causes. Together, the separable formulation and the rational basis yield an $L_2$ error of $6.88 \times 10^{-5}$.

\subsection{Viscous Burgers equation}
\label{sec:burgers}

\noindent We turn to the viscous Burgers equation~\citep{burgers1948}, a
canonical nonlinear benchmark combining nonlinear advection with small
viscous diffusion:
\begin{equation}
  \begin{cases}
    \dfrac{\partial u}{\partial t} + u\,\dfrac{\partial u}{\partial x}
      = \dfrac{0.01}{\pi}\,\dfrac{\partial^{2} u}{\partial x^{2}},
      & (t,x) \in (0,T) \times (0,1),\\[1.4ex]
    \text{IC:}\quad u(0,x) = -\sin(\pi x), & x \in [0,1],\\[0.8ex]
    \text{BC:}\quad u(t,0) = u(t,1) = 0, & t \in (0,T).
  \end{cases}
  \label{eq:burgers}
\end{equation}
We obtain the reference solution by exact linearization through the
Cole--Hopf transformation~\citep{cole1951,hopf1950}, which maps the
nonlinear problem onto the linear heat equation.

\begin{figure}[htbp]
  \centering
  \begin{subfigure}[b]{0.48\textwidth}
    \centering
    \includegraphics[width=\textwidth]{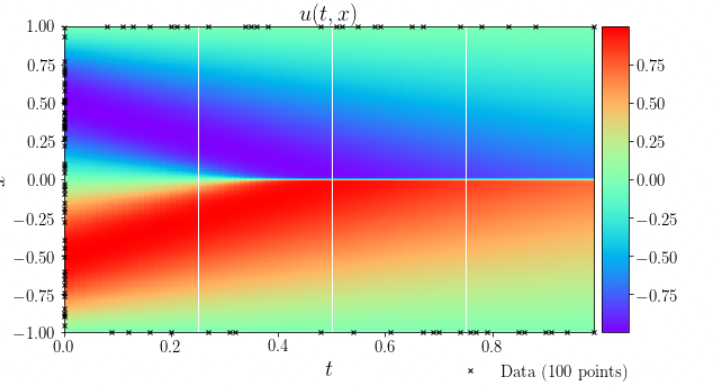}
    \caption{Contour of the predicted solution.}
    \label{fig:burgers-contour}
  \end{subfigure}
  \hfill
  \begin{subfigure}[b]{0.48\textwidth}
    \centering
    \includegraphics[width=\textwidth]{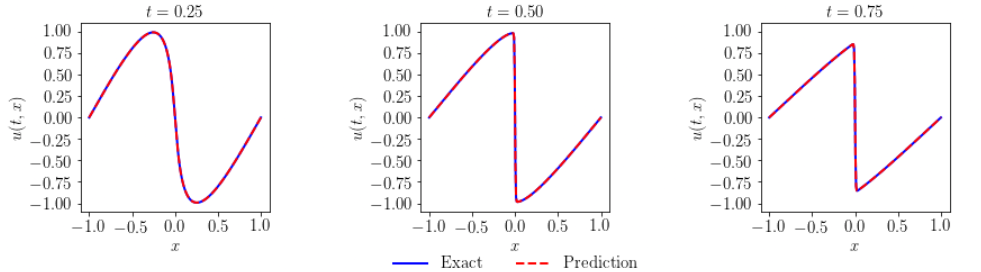}
    \caption{Temporal slices.}
    \label{fig:burgers-slices}
  \end{subfigure}
  \caption{Viscous Burgers equation~\eqref{eq:burgers}.  Relative
    $L^{2}$ error: $1.26 \times 10^{-3}$.}
  \label{fig:burgers}
\end{figure}

Figure~\ref{fig:burgers} shows (a)~the contour diagram of the predicted
solution over the space--time domain and (b)~temporal slices comparing
the prediction against the reference.  The model attains a relative
$L^{2}$ error of
\begin{equation}
  E_{L^{2}} = 1.26 \times 10^{-3},
\end{equation}
accurately resolving the steepening front induced by the nonlinear
advection term.

\subsection{Allen--Cahn equation}
\label{sec:allen-cahn}

\noindent The Allen--Cahn equation~\citep{allen1979} is a stiff
reaction--diffusion benchmark exhibiting nonlinear phase separation
toward the stable wells $u = \pm 1$:
\begin{equation}
  \begin{cases}
    u_{t} - 0.0001\,u_{xx} + 5u^{3} - 5u = 0,
      & x \in [-1,1],\; t \in [0,1],\\[0.8ex]
    u(0,x) = x^{2}\cos(\pi x), & x \in [-1,1],\\[0.8ex]
    u(t,-1) = u(t,1),\quad u_{x}(t,-1) = u_{x}(t,1),
      & t \in [0,1]\ \text{(periodic BCs).}
  \end{cases}
  \label{eq:allen-cahn}
\end{equation}
With the very small diffusion coefficient ($0.0001$) and the
strong cubic reaction term, the solution develops sharp moving
interfaces, which makes this problem notoriously difficult for
standard PINNs.

\begin{figure}[htbp]
  \centering
  \includegraphics[width=0.7\textwidth]{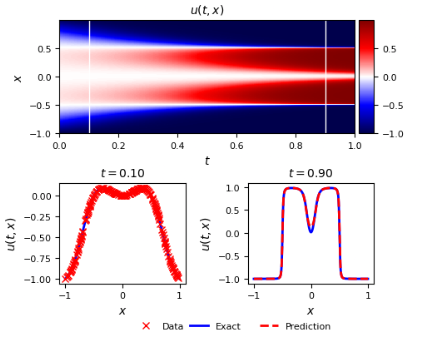}
  \caption{Allen--Cahn equation~\eqref{eq:allen-cahn}: nonlinear
    relaxation and interface formation (top: space--time contour;
    bottom: slices at $t=0.10$ and $t=0.90$ comparing data, exact, and
    predicted solutions).  Relative $L^{2}$ error:
    $2.12 \times 10^{-2}$.}
  \label{fig:allen-cahn}
\end{figure}

Figure~\ref{fig:allen-cahn} shows the relaxation dynamics and the
formation of the interfaces.  Our model reaches a relative $L^{2}$
error of
\begin{equation}
  E_{L^{2}} = 2.12 \times 10^{-2},
\end{equation}
correctly capturing the nonlinear relaxation toward the two stable
phases.

\subsection{Helmholtz equation (2D)}
\label{sec:helmholtz}

\begin{figure}[htbp]
  \centering
  \includegraphics[width=0.85\textwidth]{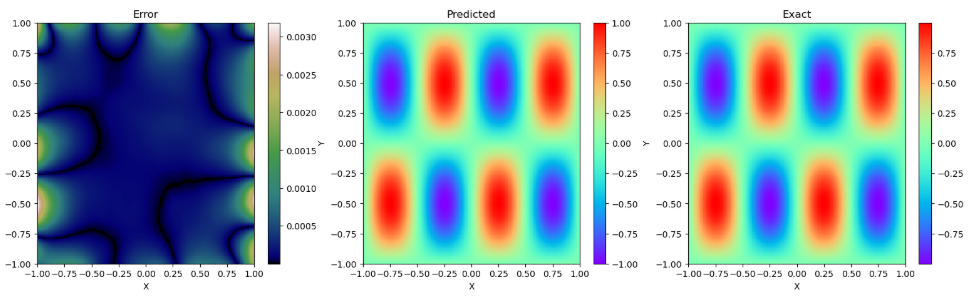}
  \caption{Two-dimensional Helmholtz equation~\eqref{eq:helmholtz}.
    Relative $L^{2}$ error: $1.01 \times 10^{-3}$.}
  \label{fig:helmholtz}
\end{figure}

\noindent We solve the two-dimensional Helmholtz equation with a manufactured
solution $u_{\mathrm{exact}}(x,y) = \sin(a_{1}\pi x)\,\sin(a_{2}\pi y)$:
\begin{equation}
  \begin{cases}
    \Delta u + k^{2} u = f(x,y), & (x,y) \in [-1,1]^{2},\\[0.8ex]
    f(x,y) = \bigl(k^{2} - (a_{1}\pi)^{2} - (a_{2}\pi)^{2}\bigr)\,
             \sin(a_{1}\pi x)\,\sin(a_{2}\pi y),\\[0.8ex]
    a_{1} = 2,\quad a_{2} = 1,\quad k = 1,\\[0.8ex]
    \text{BC:}\quad u(x,y) = 0, & (x,y) \in \partial\Omega,
  \end{cases}
  \label{eq:helmholtz}
\end{equation}
where $\Omega = [-1,1]^{2}$.  The oscillatory manufactured solution
probes the ability of the network to represent high-frequency modes in
two space dimensions.  The model achieves
\begin{equation}
  E_{L^{2}} = 1.01 \times 10^{-3},
\end{equation}
as shown in Figure~\ref{fig:helmholtz}.

\subsection{Steady advection--diffusion equation}
\label{sec:adv-diff}


\noindent With $\epsilon = 0.05$, this ODE is a convection--diffusion problem in which the convective term $u'(x)$ dominates the diffusive term $-\epsilon u''(x)$. This leads to very rapid local variations in the solution (boundary layers), which makes it a particularly demanding case for standard neural architectures. A classical MLP usually struggles to capture these steep gradients while also satisfying the boundary conditions. The problem is therefore a rigorous benchmark for testing how well the model represents multiscale solutions in the convection-dominated regime. To assess robustness, we use our EAR-ChebyKAN (Edge Adaptive Rational Chebyshev KAN) architecture, with 4 layers of 8 neurons and per-layer polynomial degrees set to $[8, 4, 4, 4]$. This configuration gives the network the local adaptive flexibility needed to follow the steep slopes of the solution. The weights are optimized with the quasi-Newton L-BFGS algorithm with a learning rate of $\mathrm{lr} = 1.0$, which gives fast convergence and high numerical accuracy in this stiff regime.  The coupled problem is
\begin{equation}
  \begin{cases}
    -\epsilon\,u''(x) + u'(x) = 0, & x \in [0,1],\quad \epsilon = 0.05,\\
    u(0) = 0,\quad u(1) = 1,
  \end{cases}
  \label{eq:adv-diff}
\end{equation}
whose exact solution is
$u(x) = \bigl(e^{x/\epsilon} - 1\bigr)/\bigl(e^{1/\epsilon} - 1\bigr)$.\\

\begin{figure}[htbp]
  \centering
  \includegraphics[width=0.75\textwidth]{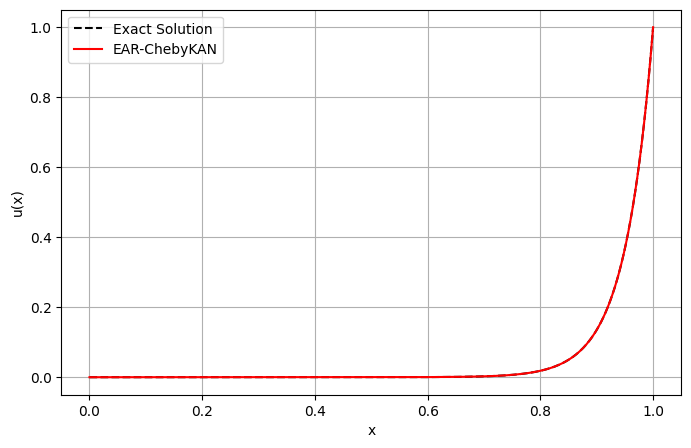}
  \caption{Steady advection--diffusion problem~\eqref{eq:adv-diff}
    with $\epsilon = 0.05$ (convection-dominated regime), with $L^2$-error $1,35\times 10^{-4}$}
  \label{fig:adv-diff}
\end{figure}

\noindent Figure~\ref{fig:adv-diff} reports the predicted profile.

\subsection{Poisson equation (2D)}
\label{sec:poisson}

\begin{figure}[htbp]
  \centering
  \includegraphics[width=0.85\textwidth]{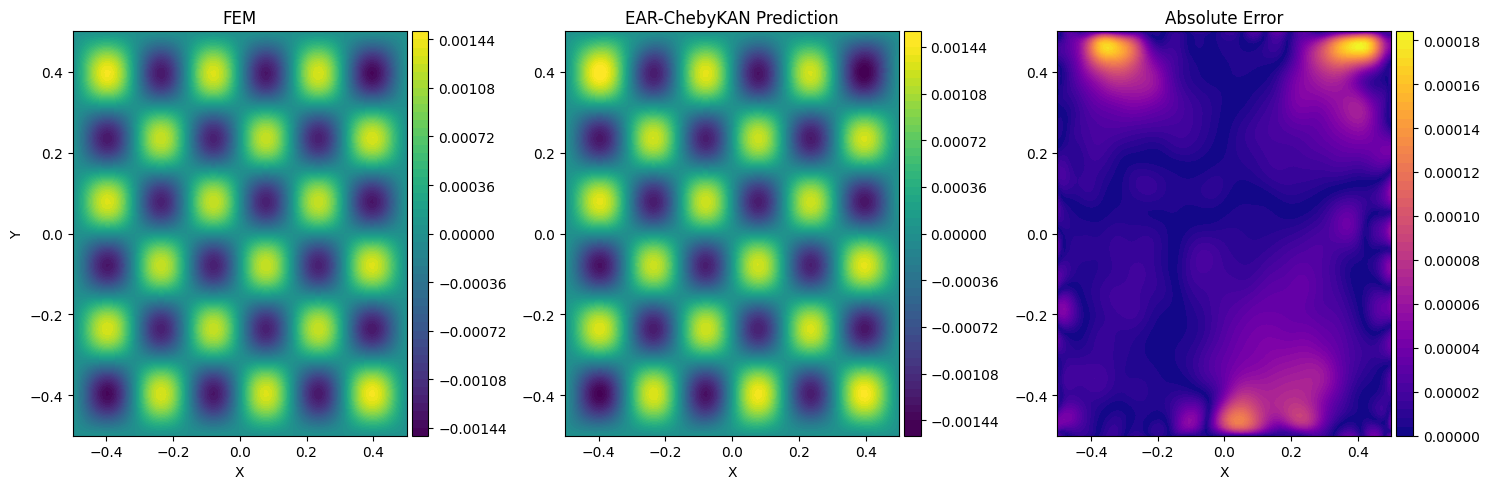}
  \caption{Two-dimensional Poisson equation~\eqref{eq:poisson} with
    high-frequency source $\sin(20x)\sin(20y)$.}
  \label{fig:poisson}
\end{figure}

\noindent We consider the Poisson equation with a high-frequency source term,
which challenges the spectral bias of neural networks:
\begin{equation}
  \begin{cases}
    \Delta u(x,y) = \sin(20x)\,\sin(20y),
      & (x,y) \in [-0.5,0.5] \times [-0.5,0.5],\\[0.8ex]
    u(x,y) = 0, & (x,y) \in \partial\bigl([-0.5,0.5]^{2}\bigr).
  \end{cases}
  \label{eq:poisson}
\end{equation}
Figure~\ref{fig:poisson} displays the numerical solution.

\noindent This test case is a major challenge for neural networks because of the high spatial frequency imposed by the source term ($k = 20$), which amplifies spectral bias and the risk of over-smoothing. To address this, the model uses a more expressive architecture with \textbf{layers of 32 neurons} and polynomial degrees set to $[8, 8, 8]$. Training follows a two-stage optimization strategy: a global exploration phase with the Adam optimizer ($\mathrm{lr} = 10^{-3}$), followed by a refinement phase with the quasi-Newton L-BFGS algorithm ($\mathrm{lr} = 1.0$) to converge to a high-precision solution. In this configuration, the model shows excellent spectral fidelity, with a mean absolute error of $2.30 \times 10^{-5}$ and a maximum error of $1.44 \times 10^{-3}$. This confirms its ability to capture complex, large-scale oscillatory structures accurately.

\subsection{Nonlinear Schr\"odinger equation}
\label{sec:schrodinger}

\noindent Raissi \emph{et~al.}~\citep{raissi} framed PINNs around implicit
Runge--Kutta (IRK) schemes: the temporal dynamics passes through the
successive stages of the scheme, so the model inherits an explicit
time-integration structure.  We take a different route here and build no
IRK scheme or Runge--Kutta-type temporal discretization into the model.
Instead, the proposed architecture approximates the solution directly,
letting us test what it can do without any auxiliary time integrator.

\begin{figure}[htbp]
  \centering
  \includegraphics[width=0.85\textwidth]{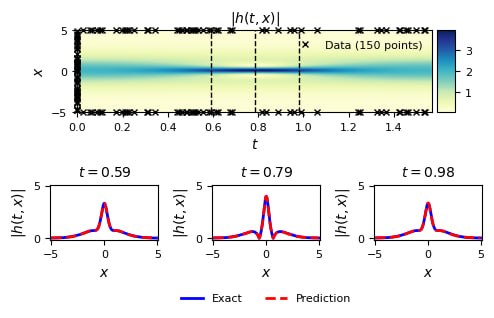}
  \caption{Nonlinear Schr\"odinger equation~\eqref{eq:schrodinger}:
    predicted solution for $(x,t) \in [-5,5]\times[0,\pi/2]$.}
  \label{fig:schrodinger}
\end{figure}

The coupled problem is the cubic nonlinear Schr\"odinger equation
\begin{equation}
  \begin{cases}
    i\,h_{t} + 0.5\,h_{xx} + |h|^{2}h = 0,
      & x \in [-5,5],\; t \in \left[0,\dfrac{\pi}{2}\right],\\[1.2ex]
    h(0,x) = 2\,\operatorname{sech}(x), & x \in [-5,5],\\[0.8ex]
    h(t,-5) = h(t,5), & t \in \left[0,\dfrac{\pi}{2}\right],\\[0.8ex]
    h_{x}(t,-5) = h_{x}(t,5), & t \in \left[0,\dfrac{\pi}{2}\right].
  \end{cases}
  \label{eq:schrodinger}
\end{equation}
Figure~\ref{fig:schrodinger} shows the predicted complex envelope.

This test case is a major challenge for PINNs because of the complex-valued nature of the field ($h = u + iv$) and the nonlinear interactions between dispersion and the self-focusing cubic term. To handle these dynamics, the model uses a $[2, 8, 8, 8, 2]$ layer architecture with polynomial degrees set to $[8, 8, 8, 4]$. Optimization is carried out with the quasi-Newton L-BFGS algorithm for 300 epochs with a learning rate of $\mathrm{lr} = 1.0$. Sampling uses $N_f = 20\,000$ interior collocation points, $N_0 = 50$ points for the initial condition and $N_b = 50$ points for the boundary conditions. In this configuration, the model captures the evolution of complex nonlinear waves very well, with $L_2$ errors of $2.79 \times 10^{-2}$ for the real part ($u$), $3.88 \times 10^{-2}$ for the imaginary part ($v$) and $1.41 \times 10^{-2}$ for the full field $h$ (where $h = u + iv$).
\subsection{Two-dimensional incompressible Navier--Stokes equations}
\label{sec:navier-stokes}

\noindent We solve the incompressible Navier--Stokes equations for the
coupled velocity and pressure fields at kinematic viscosity
$\nu = 0.01$:
\begin{equation}
  \begin{cases}
    \text{Momentum ($x$):}\quad
      u_{t} + u\,u_{x} + v\,u_{y}
      = -p_{x} + 0.01\,(u_{xx} + u_{yy}),\\[0.8ex]
    \text{Momentum ($y$):}\quad
      v_{t} + u\,v_{x} + v\,v_{y}
      = -p_{y} + 0.01\,(v_{xx} + v_{yy}),\\[0.8ex]
    \text{Continuity:}\quad u_{x} + v_{y} = 0.
  \end{cases}
  \label{eq:navier-stokes}
\end{equation}

\noindent This system couples the velocity field $(u, v)$ and the pressure field $p$ through nonlinear advective and viscous terms. It is a demanding benchmark for PINNs, mainly because the pressure gradient and the kinematic fields are hard to reconstruct at the same time. To meet this challenge, the model uses an architecture of 2 layers of 32 neurons with polynomial degrees set to $[8, 4]$. Training follows a two-stage hybrid optimization strategy: an initial exploration phase with the Adam optimizer for $3\,000$ epochs with a learning rate of $\mathrm{lr} = 10^{-3}$, followed by a refinement phase with the quasi-Newton L-BFGS algorithm for 800 epochs (with $\mathrm{lr} = 1.0$). In this configuration, the model shows excellent predictive accuracy, with an RMSE of $6.4069 \times 10^{-4}$ for the velocity magnitude and $3.2666 \times 10^{-4}$ for the pressure, both at $t = 0.5$. This confirms the approach's ability to model complex fluid flows.

\begin{figure}[htbp]
  \centering
  \includegraphics[width=0.85\textwidth]{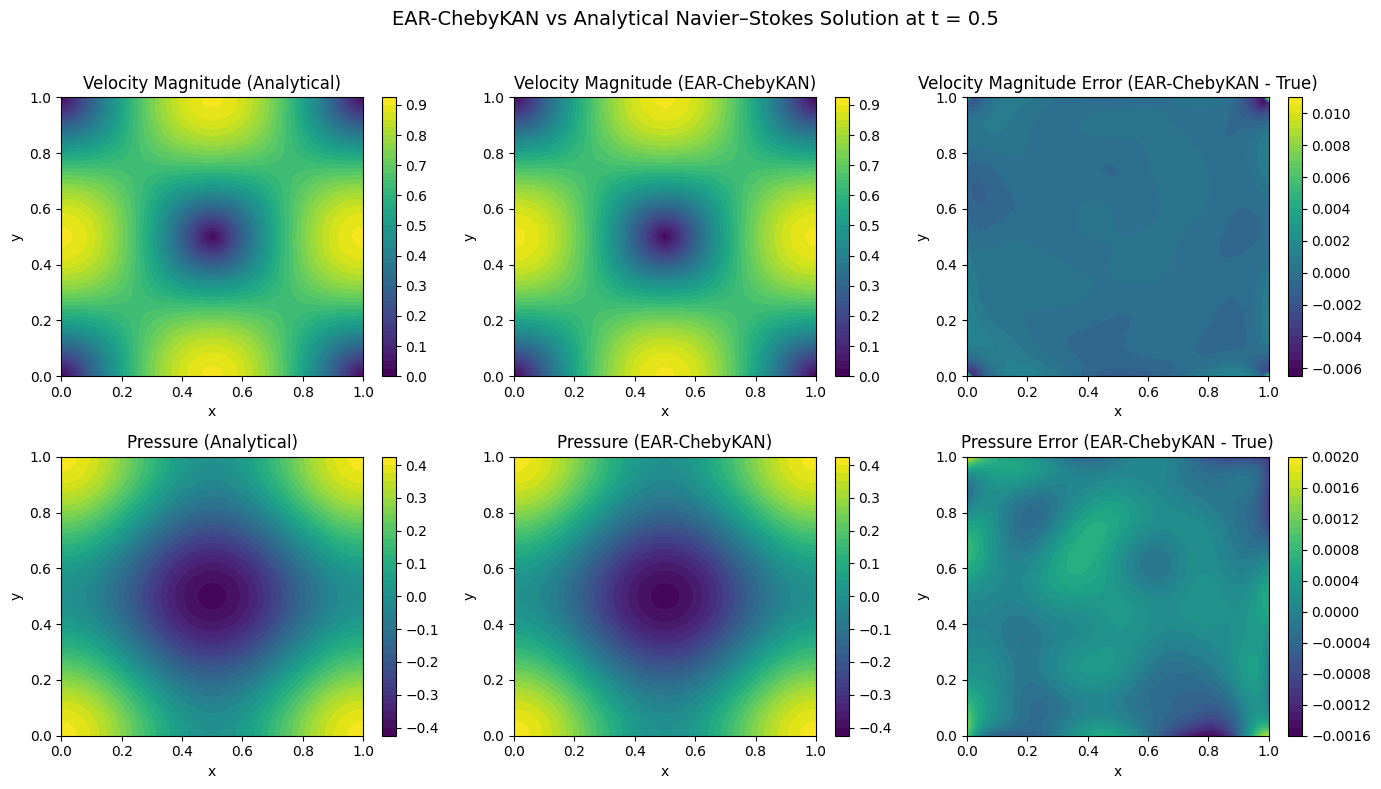}
  \caption{Two-dimensional incompressible Navier--Stokes
    equations~\eqref{eq:navier-stokes} ($\nu = 0.01$).}
  \label{fig:navier-stokes}
\end{figure}

Figure~\ref{fig:navier-stokes} shows the predicted fields.

\subsection{Stationary anisotropic diffusion--reaction}
\label{sec:anisotropic}

\noindent We now turn to a stationary anisotropic diffusion--reaction
problem
\begin{equation}
  \begin{cases}
    -\nabla\!\cdot\!(K\nabla u) + c\,u = f(x,y),
      & (x,y) \in (0,1) \times (0,1),\\
    u(x,y) = 0, & (x,y) \in \partial\Omega,
  \end{cases}
  \label{eq:anisotropic}
\end{equation}
with the anisotropic tensor and reaction coefficient
$\displaystyle{K = \begin{pmatrix} 2 & 1 \\ 1 & 3 \end{pmatrix}}$, with
  $c = 2\pi$.\\
Writing the differential operator out gives
\begin{equation}
  -2\,\frac{\partial^{2} u}{\partial x^{2}}
  -2\,\frac{\partial^{2} u}{\partial x\,\partial y}
  -3\,\frac{\partial^{2} u}{\partial y^{2}}
  + 2\pi\,u \;=\; f(x,y).
  \label{eq:anisotropic-expanded}
\end{equation}

\noindent This test case features mixed derivative terms $\frac{\partial^2 u}{\partial x \partial y}$ and complex directional variations, which require the architecture to approximate the solution very precisely in space. To meet this requirement, the model uses an architecture of 4 layers of 8 neurons with polynomial degrees set to $[8, 8, 8, 4]$. Training follows a two-stage hybrid optimization strategy: an initial exploration phase with the Adam optimizer for $3\,000$ epochs with a learning rate of $\mathrm{lr} = 10^{-3}$, followed by a refinement phase with the quasi-Newton L-BFGS algorithm for $1\,000$ epochs (with $\mathrm{lr} = 1.0$). Sampling uses $N_f = 8\,192$ interior collocation points and $N_b = 256$ boundary points per side. In this configuration, the model reaches remarkable accuracy, with an $L_2$ error of $2.29 \times 10^{-4}$. This confirms its ability to handle coupled, anisotropic differential operators rigorously.

\begin{figure}[htbp]
  \centering
  \includegraphics[width=0.85\textwidth]{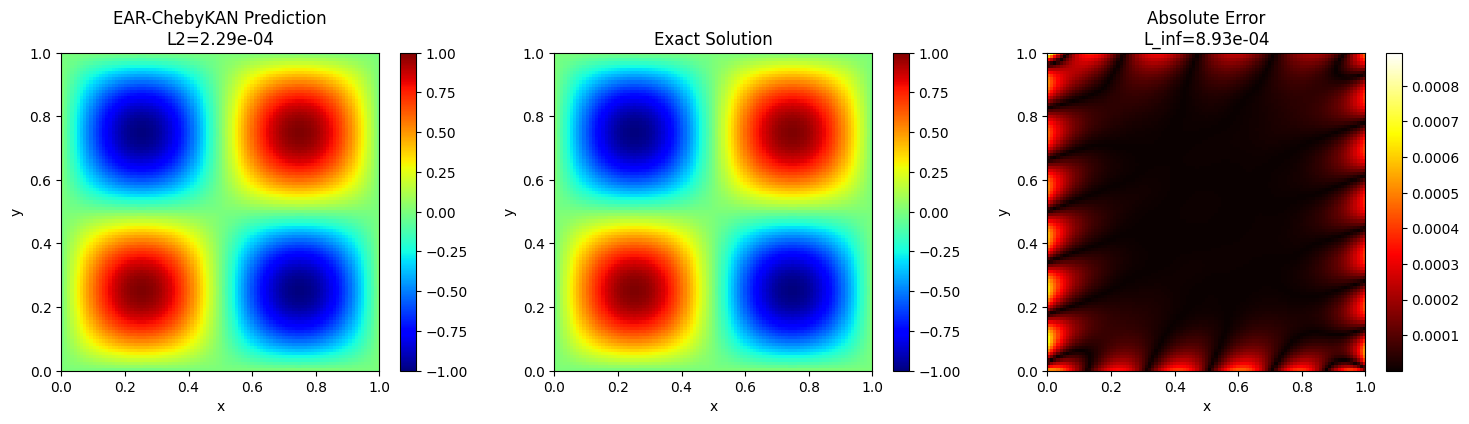}
  \caption{Stationary anisotropic diffusion--reaction
    problem~\eqref{eq:anisotropic}}
  \label{fig:anisotropic}
\end{figure}

\noindent Figure~\ref{fig:anisotropic} shows the numerical solution.

\subsection{Helmholtz equation (2D) with adaptive loss-weight annealing}
\label{sec:helmholtz-adaptive}

\noindent We also test an adaptive strategy for balancing the loss
components during training, following the gradient-based annealing of
Wang \emph{et~al.}~\citep{wang2021gradient}.  The weights change during
training so that no single term drowns out the other physical
constraints.  We compare fixed and adaptive weighting using the loss
history, the $L^{2}$ error, and the quality of the solution.

\begin{algorithm}[htbp]
  \caption{Adaptive annealing of the loss weights for the proposed model}
  \label{alg:adaptive-loss}
  \begin{algorithmic}[1]
    \Require Model parameters $\theta$, learning rate $\eta = 10^{-3}$,
      smoothing factor $\alpha = 0.9$.
    \Ensure Global loss function
      $\displaystyle \mathcal{L}(\theta) := \mathcal{L}_{r}(\theta)
        + \sum_{i=1}^{M} \lambda_{i}\,\mathcal{L}_{i}(\theta)$,
      where $\mathcal{L}_{r}(\theta)$ is the PDE residual and the
      $\mathcal{L}_{i}(\theta)$ are the data / boundary-condition terms,
      with $\lambda_{i} = 1$ for $i = 1,\dots,M$.
    \For{$n = 1, \dots, S$}
      \State (a) Compute $\hat{\lambda}_{i}$ for $i = 1,\dots,M$:
        \begin{equation*}
          \hat{\lambda}_{i} \;=\;
          \frac{\displaystyle \max_{\theta}\,
            \bigl\lvert \nabla_{\theta}\mathcal{L}_{r}(\theta_{n})
            \bigr\rvert}
           {\displaystyle \overline{\bigl\lvert
            \nabla_{\theta}\mathcal{L}_{i}(\theta_{n})
            \bigr\rvert}},
        \end{equation*}
        where $\overline{\lvert\nabla_{\theta}\mathcal{L}_{i}(\theta_{n})
        \rvert}$ denotes the mean of the gradients with respect to the
        parameters $\theta$ of the KAN layer.
      \State (b) Update the weights by moving average:
        \begin{equation*}
          \lambda_{i} = (1-\alpha)\,\lambda_{i}
            + \alpha\,\hat{\lambda}_{i},
          \qquad i = 1,\dots,M.
        \end{equation*}
      \State (c) Update the parameters $\theta$ by gradient descent:
        \begin{equation*}
          \theta_{n+1} = \theta_{n}
            - \eta\,\nabla_{\theta}\mathcal{L}_{r}(\theta_{n})
            - \eta\sum_{i=1}^{M}\lambda_{i}\,
              \nabla_{\theta}\mathcal{L}_{i}(\theta_{n}).
        \end{equation*}
    \EndFor
  \end{algorithmic}
\end{algorithm}

\begin{figure}[htbp]
  \centering
  \includegraphics[width=0.85\textwidth]{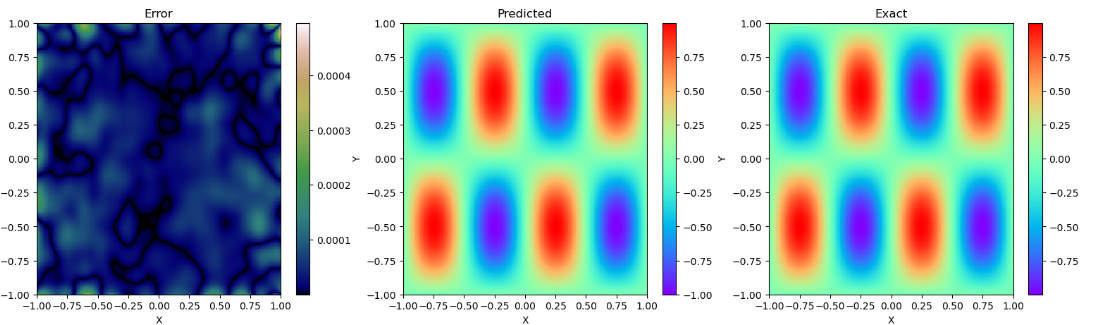}
  \caption{Two-dimensional Helmholtz equation with adaptive
    loss-weight annealing (Algorithm~\ref{alg:adaptive-loss}):
    pointwise error (left), predicted solution (middle), and exact
    solution (right).  Relative $L^{2}$ error: $1.01 \times 10^{-4}$.}
  \label{fig:helmholtz-adaptive}
\end{figure}

We revisit the Helmholtz problem from
Section~\ref{sec:helmholtz} (equation~\eqref{eq:helmholtz},
$a_{1} = 2$, $a_{2} = 1$, $k = 1$, homogeneous Dirichlet boundary
conditions).  Under the adaptive loss balancing in
Algorithm~\ref{alg:adaptive-loss}, the relative $L^{2}$ error falls to
\begin{equation}
  E_{L^{2}} = 1.01 \times 10^{-4},
  \label{eq:helmholtz-adaptive-l2}
\end{equation}
an order-of-magnitude improvement over the fixed-weighting result
($1.01 \times 10^{-3}$, Section~\ref{sec:helmholtz}).
Figure~\ref{fig:helmholtz-adaptive} shows the corresponding solution.

\subsection{Korteweg--de Vries (KdV) equation}
\label{sec:kdv}

\noindent We consider the dimensionless KdV equation~\citep{kdv1895}
with the negative-sign convention ($u \to -u$):
\begin{equation}
  \frac{\partial u}{\partial t} - 6u\,\frac{\partial u}{\partial x}
  + \frac{\partial^{3} u}{\partial x^{3}} = 0,
  \qquad (x,t) \in \Omega = [-10,20] \times [0,5],
  \label{eq:kdv}
\end{equation}

\paragraph{Initial condition}
The wave profile is prescribed at the initial time $t = 0$:
\begin{equation}
  u(x,0) = u_{0}(x), \qquad x \in [a,b],
  \label{eq:kdv-ic}
\end{equation}
using the classical single-soliton profile
\begin{equation}
  u_{0}(x) = 2c\,\operatorname{sech}^{2}\!\left(
    \frac{\sqrt{c}}{2}\,(x - x_{0}) \right).
  \label{eq:kdv-soliton}
\end{equation}

To assess our architecture's ability to handle nonlinear systems that couple convective, nonlinear and dispersive effects (typically the propagation and interaction of solitons), we consider the Korteweg--de Vries (KdV) equation. For this test case, the model uses a $[2, 8, 8, 1]$ layer architecture with polynomial degrees set to $[8, 8, 4]$. Training follows a two-stage hybrid optimization strategy: a global exploration phase with the Adam optimizer for $15\,000$ epochs with a learning rate of $\mathrm{lr} = 10^{-3}$, followed by a refinement phase with the quasi-Newton L-BFGS algorithm for 300 epochs with a learning rate of $\mathrm{lr} = 0.1$. Training relies on dense sampling of the space--time domain: $10\,000$ interior collocation points to enforce the PDE, 500 points for the initial condition (IC), 100 points for the boundary conditions (BC), and 200 synthetic measurement points randomly distributed in the domain to assess the model's robustness in a hybrid (physics--data) setting.

\noindent We use the dimensionless KdV equation with the negative sign convention ($u \mapsto -u$)
\begin{equation}
  \frac{\partial u}{\partial t} - 6u\frac{\partial u}{\partial x} + \frac{\partial^3 u}{\partial x^3} = 0,
  \qquad (x,t) \in \Omega = [-10, 20] \times [0, 5].
  \label{eq:kdv}
\end{equation}
Under this convention, the soliton appears as a trough (negative amplitude) rather than a peak. This is physically equivalent to the standard form through a change of sign of the dependent variable. The domain $\Omega$ is asymmetric by design. At speed $c = 2$, the soliton starts at $x = 0$ and reaches $x \approx 10$ by $t = 5$, so the right boundary at $x = 20$ leaves a comfortable margin. We do not extend the domain further (e.g., to $x = 100$) because a larger domain spreads the randomly sampled collocation points over flat, featureless regions, which makes it harder for the network to resolve the sharp soliton trough.\\

\noindent Equation~\eqref{eq:kdv} admits the travelling-wave solution
\begin{equation}
  u(x,t) = -\frac{c}{2}\,\cosh^{-2}\!\left(\frac{\sqrt{c}}{2}\,(x - ct)\right),
\end{equation}
where $c$ is the wave speed. We use $c = 2$ by default, which gives a trough depth of $-1$.

\begin{figure}[htbp]
  \centering
  \includegraphics[width=\textwidth]{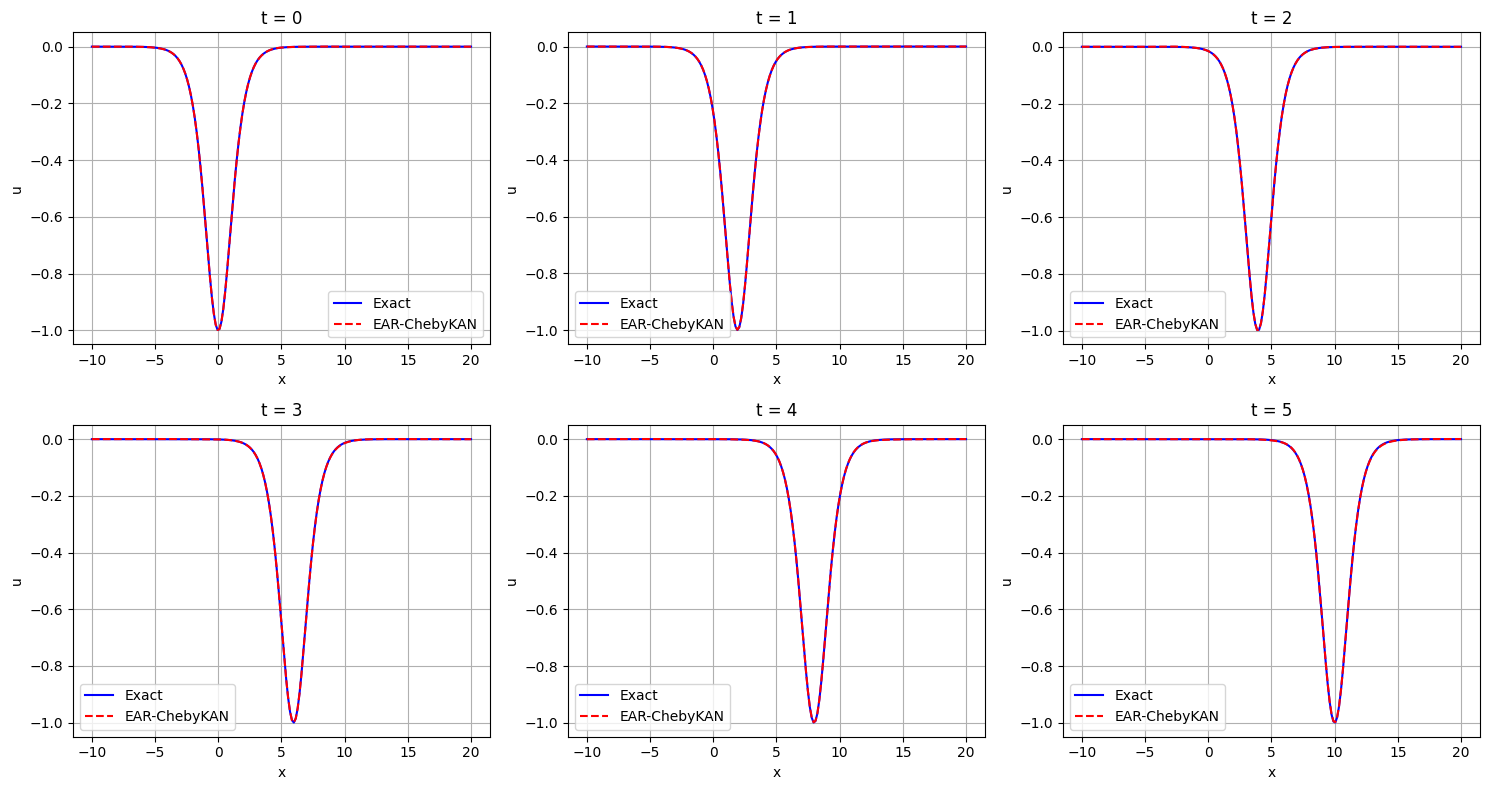}
  \caption{KdV equation~\eqref{eq:kdv}: time snapshots at
    $t = 0,1,\dots,5$ comparing the exact single-soliton solution
    (solid blue) with the predicted solution (dashed red).  Relative
    $L^{2}$ error: $1,37 \times 10^{-3}$.}
  \label{fig:kdv}
\end{figure}

Figure~\ref{fig:kdv} compares time snapshots of the predicted soliton at $t = 0, 1, \dots, 5$ with the exact solution.  The model accurately
preserves the shape and speed of the solitary wave across the full horizon, with a relative $L^{2}$ error of
\begin{equation}
  E_{L^{2}} = 1.37 \times 10^{-3}.
\end{equation}

\subsection{Results and discussion: Allen--Cahn and Burgers benchmarks}
\label{sec:discussion}

\noindent To place our results within the recent literature on
Kolmogorov--Arnold physics-informed solvers, we compare our model,
evaluated here in its static configuration, i.e.\ \emph{without}
adaptive resampling (RAD) or dynamic rebalancing (RBA), against two
representative adaptive strategies reported in the literature for the
Allen--Cahn and Burgers equations.

\paragraph{AdaptiveGrid-PIKAN.}
In~\citep{jaxkan2024}, the authors introduce \texttt{jaxKAN}, a
JAX/Flax training framework that accelerates the training of
physics-informed Kolmogorov--Arnold networks (PIKANs) built on the
Kolmogorov--Arnold representation~\citep{liu}; Chebyshev
polynomial-based KANs~\citep{chebkan2024} are among the efficient KAN
variants proposed for nonlinear function approximation.  Training
relies on a structured adaptive strategy:
\begin{itemize}
  \item \textbf{Network architecture:} compact PIKAN architectures,
    typically of shape $[2,8,8,1]$ with B-splines of order $k=3$.
  \item \textbf{Dynamic grid extension and adaptation:} training
    starts from a coarse grid ($G = 3$ intervals); the grid is then
    extended in stages ($G \to 7/8 \to 12/14/15$) during training to
    refine the basis functions.
  \item \textbf{Adaptive optimizer state transition:} to avoid sharp
    loss spikes when the grid is extended, the optimizer state
    (Adam/Nesterov) is carried over instead of being reset: the
    first- and second-order moments ($m$, $v$) of the spline
    parameters are linearly re-interpolated, and the learning rate is
    reduced after each extension.
  \item \textbf{Adaptive loss weighting (residual-based attention,
    RBA):} each collocation point receives a self-adaptive weight
    $\alpha_{k,i}$, updated continuously according to the local
    residual magnitude~\citep{rba2024}.
  \item \textbf{Adaptive point resampling (residual-based adaptive
    distribution, RAD):} collocation points are resampled
    periodically so that they concentrate in regions where the PDE
    residual is largest~\citep{wu2023rad}.
\end{itemize}
The results reported for $10^{5}$ epochs with
$N_{f} = 2^{12} = 4096$ collocation points, measured by the relative
$L^{2}$ error against the reference solution ($E_{L^{2}}$), are:
\begin{itemize}
  \item \textbf{Burgers equation:} reference PIKAN without adaptive
    training: $13.504\%$; adaptive PIKAN (\texttt{jaxKAN}):
    $2.430\%$.
  \item \textbf{Allen--Cahn equation:} reference PIKAN without
    adaptive training: $44.430\%$; adaptive PIKAN (\texttt{jaxKAN},
    $1\,584$ parameters): $1.414\%$.
\end{itemize}

\paragraph{Adaptive resampling for Allen--Cahn.}
In~\citep{adaptivepinn2024} (``Solving Allen--Cahn and Cahn--Hilliard
Equations using the Adaptive Physics Informed Neural Networks''), the
authors report the following progression on the Allen--Cahn equation:
\begin{enumerate}
  \item \textbf{Base PINN:} the standard PINN applied directly fails
    to learn the solution, and the relative $L^{2}$ error stagnates
    around $0.99$ ($9.90 \times 10^{-1}$).
  \item \textbf{Weighted loss:} a larger weight ($C_{0}=100$) on the
    initial condition slightly improves the prediction near $t=0$,
    but the network still fails to converge over the rest of the
    temporal domain (relative $L^{2}$ error $= 0.522$).
  \item \textbf{Mini-batching strategy:} mini-batches (batch size
    $32$, $100$ epochs, $4$ hidden layers of $128$ neurons,
    $N_{u} = 512$) ease convergence considerably and bring the
    relative $L^{2}$ error down to $3.25 \times 10^{-2}$.
  \item \textbf{Adaptive spatial resampling:} the collocation points
    are resampled periodically to target the regions where the
    network $\mathcal{F}$ shows the largest error.  Using $2\,000$
    initial collocation points plus $200$ resampled points per
    iteration gives the best result, with a relative $L^{2}$ error of
    $2.33 \times 10^{-2}$, at a considerably reduced computational
    cost.
\end{enumerate}

\paragraph{Our model.}
To assess our model without adaptive RAD resampling or RBA weight
balancing, we test it on the two PDEs above.
\begin{itemize}
  \item \textbf{Allen--Cahn equation.} Training data: $N_{0} = 200$
    initial/boundary points and $N_{f} = 10\,000$ continuous
    collocation points.  Optimization: L-BFGS over $9\,000$ epochs.
    Without any adaptive RAD/RBA strategy, our model reaches a
    relative $L^{2}$ error of
    \begin{equation}
      E_{L^{2}} = 2.12 \times 10^{-2}.
      \label{eq:our-allen-cahn}
    \end{equation}
  \item \textbf{Burgers equation.} We use a compact $4$-layer
    structure $[2,8,8,8,1]$ with polynomial degrees $[8,8,8,4]$ for
    the successive layers.  Training data: $N_{0} = 200$
    initial/boundary points and $N_{f} = 10\,000$ continuous
    collocation points.  Optimization: Adam over $9\,000$ epochs.
    Result:
    \begin{equation}
      E_{L^{2}} = 1.26 \times 10^{-3}.
      \label{eq:our-burgers}
    \end{equation}
\end{itemize}

Table~\ref{tab:comparison} summarizes these performances and shows the
competitiveness and numerical efficiency of our model, evaluated here
in its static configuration (no adaptive RAD resampling, no dynamic
RBA rebalancing).

\begin{table}[htbp]
  \centering
  \caption{Relative $L^{2}$ errors on the Allen--Cahn and Burgers
    benchmarks: our model (static configuration) versus representative
    adaptive strategies from the literature.}
  \label{tab:comparison}
  \begin{tabular}{llcc}
    \toprule
    Method & Configuration & Allen--Cahn $E_{L^{2}}$ & Burgers $E_{L^{2}}$ \\
    \midrule
    Reference PIKAN~\citep{jaxkan2024} & static & $4.44 \times 10^{-1}$ & $1.35 \times 10^{-1}$ \\
    Adaptive PIKAN (\texttt{jaxKAN})~\citep{jaxkan2024} & RAD + RBA + grid adapt. & $1.41 \times 10^{-2}$ & $2.43 \times 10^{-2}$ \\
    Base PINN~\citep{adaptivepinn2024} & static & $9.90 \times 10^{-1}$ & --- \\
    Weighted-loss PINN~\citep{adaptivepinn2024} & static & $5.22 \times 10^{-1}$ & --- \\
    Mini-batch PINN~\citep{adaptivepinn2024} & mini-batching & $3.25 \times 10^{-2}$ & --- \\
    Adaptive-resampling PINN~\citep{adaptivepinn2024} & adapt. resampling & $2.33 \times 10^{-2}$ & --- \\
    \midrule
    \textbf{Our model} & \textbf{static (no RAD/RBA)} & $\mathbf{2.12 \times 10^{-2}}$ & $\mathbf{1.26 \times 10^{-3}}$ \\
    \bottomrule
  \end{tabular}
\end{table}

\paragraph{Burgers equation: accuracy and computational economy.}
The discrete-time PINN-IRK method ($q = 500$ stages) reports a
slightly lower error ($8.2 \times 10^{-4}$)~\citep{raissi}, but it
carries a heavy computational burden: an implicit $500$-stage
Runge--Kutta algebraic system has to be solved at every time step.
Our model instead represents the entire space--time domain in
continuous time and keeps a comparable level of accuracy, at a
fraction of the computational cost.

\paragraph{Allen--Cahn equation: robustness on stiff problems.}
On the Allen--Cahn equation, the PINN-IRK method of Raissi
\emph{et~al.}~\citep{raissi} uses a discrete-time scheme with
$q = 500$ Runge--Kutta stages to perform a direct time jump of
$\Delta t = 0.8$ ($t = 0.1 \to t = 0.9$), reaching a relative error of
$6.99 \times 10^{-3}$.  This comes at a very high integration cost,
and the solution cannot be evaluated continuously over the whole time
interval; our continuous-time model instead provides the full
space--time field in a single training.

\section{Conclusion and further perspectives}

We have introduced the Edge-Adaptive Rational ChebyKAN (EAR-ChebyKAN)
layer, a physics-informed Kolmogorov-Arnold architecture built from
three ingredients: (i)~rational Chebyshev-Pad\'e edge functions
$R=P/Q$ with a sign-preserving anti-singularity regularization of the
denominator, which extend polynomial KANs toward solutions with sharp
gradients, poles, and near-singular features; (ii)~a learnable
hyperbolic normalization $\xi=\tanh((x-\mu)/\theta)$ whose center
$\mu$ and scale $\theta$ are optimized together with the network
weights, turning a rigid spectral basis into a localized adaptive
approximator; and (iii)~an efficient tensorized implementation with
vectorized Chebyshev evaluation, \texttt{einsum} contraction, and a
coarse-to-fine degree schedule.

In a static configuration, without adaptive resampling,
residual-based attention, or implicit time integration, the model
attains relative $L^2$ errors from $6.88\times10^{-5}$ to
$2.12\times10^{-2}$ over a broad benchmark suite covering singular
ordinary differential equations and advection-dominated,
reaction-diffusion, dispersive, and incompressible flow problems.  The
separable variant, built on a rank-$R$ canonical polyadic
decomposition with EAR-ChebyKAN spatial and temporal branches, cuts
the high-speed advection error by more than three orders of magnitude
(from $2.09\times10^{-1}$ to $6.88\times10^{-5}$), which shows that
shaping the ansatz to the physics of the problem can be more effective
than adding adaptive training machinery.  On the Allen-Cahn and
Burgers benchmarks, the static model stands as competitive with recent
adaptive PIKAN strategies.

Several directions remain open.  A rigorous approximation-theoretic
analysis of rational Chebyshev KAN edges, in particular the interplay
between the Pad\'e denominator and the learnable $(\mu,\theta)$
normalization, would put the observed accuracy on firm theoretical
ground.  The rank $R$ of the separable ansatz is currently fixed;
making it adaptive, for instance driven by the residual spectrum, is a
natural next step.  Extensions to three-dimensional problems, inverse
problems, and operator learning, together with a systematic ablation
against SPINN architectures with MLP branches to isolate the
contribution of the rational Chebyshev edges, are left for future work.


\bibliographystyle{unsrtnat}
\bibliography{reference1}

@article{raissi,
  author  = {Raissi, Maziar and Perdikaris, Paris and Karniadakis, George E.},
  title   = {Physics-informed neural networks: {A} deep learning framework
             for solving forward and inverse problems involving nonlinear
             partial differential equations},
  journal = {Journal of Computational Physics},
  volume  = {378},
  pages   = {686--707},
  year    = {2019},
}

@misc{liu,
  author        = {Liu, Ziming and Wang, Yixuan and Vaidya, Sachin and
                   Ruehle, Fabian and Halverson, James and
                   Solja{\v{c}}i{\'c}, Marin and Hou, Thomas Y. and
                   Tegmark, Max},
  title         = {{KAN}: {K}olmogorov-{A}rnold {N}etworks},
  year          = {2024},
  note = {arXiv:2404.19756 [cs.LG]}
}

@article{jaxkan2024,
  author  = {Rigas, Spyros and Papachristou, Michalis and
             Papadopoulos, Theofilos and Anagnostopoulos, Fotios and
             Alexandridis, Georgios},
  title   = {Adaptive {T}raining of {G}rid-{D}ependent
             {P}hysics-{I}nformed {K}olmogorov-{A}rnold {N}etworks},
  journal = {IEEE Access},
  volume  = {12},
  pages   = {176982--176998},
  year    = {2024},
  note    = {arXiv:2407.17611}
}

@article{adaptivepinn2024,
  author  = {Wight, Colby L. and Zhao, Jia},
  title   = {Solving {A}llen-{C}ahn and {C}ahn-{H}illiard {E}quations using
             the {A}daptive {P}hysics {I}nformed {N}eural {N}etworks},
  journal = {Communications in Computational Physics},
  volume  = {29},
  number  = {3},
  pages   = {930--954},
  year    = {2021},
  note    = {arXiv:2007.04542}
}

@article{rba2024,
  author  = {Anagnostopoulos, Sokratis J. and Toscano, Juan Diego and
             Stergiopulos, Nikolaos and Karniadakis, George Em},
  title   = {Residual-based attention in physics-informed neural networks},
  journal = {Computer Methods in Applied Mechanics and Engineering},
  volume  = {421},
  pages   = {116805},
  year    = {2024},
  note    = {arXiv:2307.00379}
}

@article{wu2023rad,
  author  = {Wu, Chenxi and Zhu, Min and Tan, Qinyang and Kartha, Yadhu and
             Lu, Lu},
  title   = {A comprehensive study of non-adaptive and residual-based
             adaptive sampling for physics-informed neural networks},
  journal = {Computer Methods in Applied Mechanics and Engineering},
  volume  = {403},
  pages   = {115671},
  year    = {2023},
  note    = {arXiv:2207.10289}
}

@article{wang2021gradient,
  author  = {Wang, Sifan and Teng, Yujun and Perdikaris, Paris},
  title   = {Understanding and mitigating gradient flow pathologies in
             physics-informed neural networks},
  journal = {SIAM Journal on Scientific Computing},
  volume  = {43},
  number  = {5},
  pages   = {A3055--A3081},
  year    = {2021},
}

@article{cole1951,
  author  = {Cole, Julian D.},
  title   = {On a quasi-linear parabolic equation occurring in aerodynamics},
  journal = {Quarterly of Applied Mathematics},
  volume  = {9},
  number  = {3},
  pages   = {225--236},
  year    = {1951},
}

@article{hopf1950,
  author  = {Hopf, Eberhard},
  title   = {The partial differential equation $u_t+uu_x=\mu u_{xx}$},
  journal = {Communications on Pure and Applied Mathematics},
  volume  = {3},
  number  = {3},
  pages   = {201--230},
  year    = {1950},
}

@article{allen1979,
  author  = {Allen, Samuel M. and Cahn, John W.},
  title   = {A microscopic theory for antiphase boundary motion and its
             application to antiphase domain coarsening},
  journal = {Acta Metallurgica},
  volume  = {27},
  number  = {6},
  pages   = {1085--1095},
  year    = {1979},
}

@article{burgers1948,
  author  = {Burgers, J. M.},
  title   = {A mathematical model illustrating the theory of turbulence},
  journal = {Advances in Applied Mechanics},
  volume  = {1},
  pages   = {171--199},
  year    = {1948},
}

@article{kdv1895,
  author  = {Korteweg, Diederik J. and de Vries, Gustav},
  title   = {{XLI}. {O}n the change of form of long waves advancing in a
             rectangular canal, and on a new type of long stationary waves},
  journal = {The London, Edinburgh, and Dublin Philosophical Magazine and
             Journal of Science},
  volume  = {39},
  number  = {240},
  pages   = {422--443},
  year    = {1895},
}

@article{arnold1957,
  author  = {Arnold, Vladimir I.},
  title   = {On functions of three variables},
  journal = {Doklady Akademii Nauk {SSSR}},
  volume  = {114},
  number  = {4},
  pages   = {679--681},
  year    = {1957}
}

@misc{baty2024,
  author        = {Baty, Hubert},
  title         = {A hands-on introduction to {P}hysics-{I}nformed {N}eural
                   {N}etworks for solving partial differential equations
                   with benchmark tests taken from astrophysics and plasma
                   physics},
  year          = {2024},
  note          = {{HAL} preprint hal-04491808, submitted 6 {M}ar 2024}
}

@book{baker,
  author    = {Baker, George A., Jr.},
  title     = {Essentials of {P}ad{\'e} Approximants},
  publisher = {Academic Press},
  address   = {New York and London},
  year      = {1975},
  isbn      = {978-0-12-074855-6}
}

@book{baker96,
  author    = {Baker, George A., Jr. and Graves-Morris, Peter R.},
  title     = {Pad{\'e} Approximants},
  edition   = {2nd},
  series    = {Encyclopedia of Mathematics and its Applications},
  volume    = {59},
  publisher = {Cambridge University Press},
  address   = {Cambridge},
  year      = {1996},
  isbn      = {978-0-521-45007-2},
}

@article{deresse23,
  author    = {Deresse, Alemayehu Tamirie and Dufera, Tamirat Temesgen},
  title     = {Exploring {P}hysics-{I}nformed {N}eural {N}etworks for the
               {G}eneralized {N}onlinear {S}ine-{G}ordon {E}quation},
  journal   = {Applied Computational Intelligence and Soft Computing},
  volume    = {2024},
  year      = {2024},
  articleno = {3328977},
}

@misc{ganga24,
  author        = {Ganga, Sai and Uddin, Ziya},
  title         = {Exploring {P}hysics-{I}nformed {N}eural {N}etworks:
                   {F}rom {F}undamentals to {A}pplications in {C}omplex
                   {S}ystems},
  year          = {2024},
  note = {arXiv:2410.00422 [cs.CE]}
}

@incollection{gragg,
  author    = {Gragg, William B.},
  title     = {Laurent, {F}ourier and {C}hebyshev-{P}ad{\'e} Tables},
  booktitle = {Pad{\'e} and Rational Approximation: Theory and Applications},
  editor    = {Saff, Edward B. and Varga, Richard S.},
  publisher = {Academic Press},
  address   = {New York},
  year      = {1977},
  pages     = {61--72}
}

@book{mason,
  author    = {Mason, John C. and Handscomb, David C.},
  title     = {{C}hebyshev Polynomials},
  publisher = {Chapman \& Hall/CRC},
  address   = {Boca Raton},
  year      = {2003},
  isbn      = {0-8493-0355-9}
}

@book{KLS,
  author    = {Koekoek, Roelof and Lesky, Peter A. and Swarttouw, Ren{\'e} F.},
  title     = {{H}ypergeometric {O}rthogonal {P}olynomials and Their $q$-{A}nalogues},
  publisher = {Springer},
  address   = {Berlin},
  series    = {Springer Monographs in Mathematics},
  year      = {2010},
  isbn      = {9783642050138},
}

@article{Koepf-Schmersau2,
  author  = {Koepf, Wolfram and Schmersau, Dieter},
  title   = {Representations of orthogonal polynomials},
  journal = {Journal of Computational and Applied Mathematics},
  volume  = {90},
  number  = {1},
  pages   = {57--94},
  year    = {1998},
}

@article{kolmogorov1957,
  author  = {Kolmogorov, Andrey N.},
  title   = {On the representation of continuous functions of many
             variables by superposition of continuous functions of
             one variable and addition},
  journal = {Doklady Akademii Nauk {SSSR}},
  volume  = {114},
  number  = {5},
  pages   = {953--956},
  year    = {1957}
}

@article{ndeuzoumbet,
  author  = {Ndeuzoumbet, Siniki and Daoussa Haggar, M. S. and
             Mampassi, Benjamin},
  title   = {On an extension of {C}hebyshev-{P}ad{\'e} approximants},
  journal = {Theoretical Mathematics \& Applications},
  volume  = {6},
  number  = {4},
  pages   = {103--116},
  year    = {2016},
  publisher = {Scienpress},
}

@misc{patra24,
  author        = {Patra, Subhajit and Panda, Sonali and Parida, Bikram
                   Keshari and Arya, Mahima and Jacobs, Kurt and
                   Bondar, Denys I. and Sen, Abhijit},
  title         = {{P}hysics {I}nformed {K}olmogorov-{A}rnold {N}eural
                   {N}etworks for {D}ynamical {A}nalysis via
                   {E}fficent-{KAN} and {WAV}-{KAN}},
  year          = {2024},
  note          = {arXiv:2407.18373 [cs.LG], v2, 29 {J}ul 2024. Title spelling (``{E}fficent-{KAN}'')
                   as published on arXiv}
}

@article{hieber2021,
  author  = {Schmidt-Hieber, Johannes},
  title   = {The {K}olmogorov-{A}rnold representation theorem revisited},
  journal = {Neural Networks},
  volume  = {137},
  pages   = {119--126},
  year    = {2021},
}

@article{trefethen85,
  author  = {Trefethen, Lloyd N. and Gutknecht, Martin H.},
  title   = {On convergence and degeneracy in rational {P}ad{\'e} and
             {C}hebyshev approximation},
  journal = {SIAM Journal on Mathematical Analysis},
  volume  = {16},
  number  = {1},
  pages   = {198--210},
  year    = {1985},
}

@book{trefethen,
  author    = {Trefethen, Lloyd N.},
  title     = {Approximation Theory and Approximation Practice},
  edition   = {Extended},
  series    = {Other Titles in Applied Mathematics},
  volume    = {164},
  publisher = {Society for Industrial and Applied Mathematics},
  address   = {Philadelphia},
  year      = {2019},
  isbn      = {978-1-61197-593-2},
}

@misc{mostajeran2025,
  author        = {Mostajeran, Farinaz and Faroughi, Salah A.},
  title         = {Scaled-c{PIKAN}s: {D}omain {S}caling in {C}hebyshev-based
                   {P}hysics-informed {K}olmogorov-{A}rnold {N}etworks},
  year          = {2025},
  note          = {arXiv:2501.02762 [math.NA]}
}

@misc{chebkan2024,
  author       = {Sidharth, S. S. and Gokul, R. and Anas, K. P. and
                  Keerthana, A. R.},
  title        = {Chebyshev {P}olynomial-{B}ased {K}olmogorov-{A}rnold
                  {N}etworks: {A}n {E}fficient {A}rchitecture for
                  {N}onlinear {F}unction {A}pproximation},
  howpublished = {arXiv preprint arXiv:2405.07200},
  year         = {2024},
  note         = {arxiv.org/abs/2405.07200}
}

@inproceedings{cho2023spinn,
  author = {Cho, Junwoo and Nam, Seungtae and Yang, Hyunmo and Yun, Seok-Bae
            and Hong, Youngjoon and Park, Eunbyung},
  title = {Separable {P}hysics-{I}nformed {N}eural {N}etworks},
  booktitle = {Advances in Neural Information Processing Systems 36
               ({NeurIPS} 2023)},
  year = {2023},
  note = {arXiv:2306.15969 [cs.LG]}
}

@misc{chebpikan2024,
  author = {Guo, Chunyu and Sun, Lucheng and Li, Shilong and Yuan, Zelong
            and Wang, Chao},
  title = {Physics-informed {K}olmogorov-{A}rnold {N}etwork with {C}hebyshev
           {P}olynomials for {F}luid {M}echanics},
  year = {2024},
  note = {arXiv:2411.04516 [physics.flu-dyn]}
}

@article{kinn2024,
  author = {Wang, Yizheng and Sun, Jia and Bai, Jinshuai and Anitescu, Cosmin
            and Eshaghi, Mohammad Sadegh and Zhuang, Xiaoying and
            Rabczuk, Timon and Liu, Yinghua},
  title = {Kolmogorov {A}rnold {I}nformed neural network: {A} physics-informed
           deep learning framework for solving forward and inverse problems
           based on {K}olmogorov {A}rnold {N}etworks},
  journal = {Computer Methods in Applied Mechanics and Engineering},
  volume = {433},
  pages = {117518},
  year = {2025},
  note = {arXiv:2406.11045 [cs.LG]}
}

@misc{fastkan2024,
  author = {Li, Ziyao},
  title = {Kolmogorov-{A}rnold {N}etworks are {R}adial {B}asis {F}unction
           {N}etworks},
  year = {2024},
  note = {arXiv:2405.06721 [cs.LG]}
}

@misc{wavkan2024,
  author = {Bozorgasl, Zavareh and Chen, Hao},
  title = {{Wav}-{KAN}: {Wavelet} {Kolmogorov}-{Arnold} {Networks}},
  year = {2024},
  note = {arXiv:2405.12832 [cs.LG]}
}

@misc{fkan2024,
  author = {Mehrabian, Ali and Adi, Parsa Mojarad and Heidari, Moein
            and Hacihaliloglu, Ilker},
  title = {Implicit {Neural} {Representations} with {Fourier}
           {Kolmogorov}-{Arnold} {Networks}},
  year = {2024},
  note = {arXiv:2409.09323 [cs.CV]}
}

\end{document}